\documentclass[sn-mathphys-num]{sn-jnl}

\usepackage{graphicx}%
\usepackage{multirow,longtable}%
\usepackage{amsmath,amssymb,amsfonts}%
\usepackage{amsthm}%
\usepackage{mathrsfs}%
\usepackage[title]{appendix}%
\usepackage{xcolor}%
\usepackage{subfigure}
\usepackage{textcomp}%
\usepackage{manyfoot}%
\usepackage{booktabs}%
\usepackage{algorithm}%
\usepackage{algorithmic}  
\usepackage{listings}%

\theoremstyle{thmstyleone}%
\newtheorem{theorem}{Theorem}
\newtheorem{lemma}{Lemma}%
\newtheorem{corollary}{Corollary}
\theoremstyle{thmstyletwo}%

\theoremstyle{thmstylethree}%
\newtheorem{definition}{Definition}%

\begin{document}

\title{A Second-Order Descent Interior-Point Algorithm for Optimization with General Inequality Constraints}


\author*[1]{\fnm{Yonggang} \sur{Pei}}\email{peiyg@htu.edu.cn}
%
\author[1]{\fnm{Yubing} \sur{Lin}}\email{linyubing@stu.htu.edu}

\author[2]{\fnm{Shuowen} \sur{Fu}}\email{fsw@stu.htu.edu.cn}
\author[2]{\fnm{Zhuohan} \sur{Li}}\email{lizhuohan2025@stu.htu.edu.cn}
\author[2]{\fnm{Detong} \sur{Zhu}}\email{dtzhu@shnu.edu.cn}
%
\affil[1]{\orgdiv{School of Mathematics and Statistics}, \orgname{Henan Normal University}, \city{Xinxiang},\orgaddress{\street{} \postcode{453007},~\state{}\country{China}}}
%
%


\abstract{Motivated by the homogeneous second-order descent method (HSODM; Zhang et al., 2025, Mathematics of Operations Research), which was introduced for unconstrained optimization, this paper considers general inequality constrainted optimization and develops a second-order descent algorithm based on interior-point methods (SODIPA).
In each iteration, we adopt the composite-step approach and reduced-Hessian technique to transform the linearly constrained subproblem into an unconstrained formulation, where the trial step is decomposed into a normal step and a tangential step. The homogenization technique then enables us to compute the tangential step by solving an eigenvalue minimization subproblem. 
Once the trial step is generated, a line search procedure is employed to determine the next iterate point while ensuring sufficient decrease of the penalty function.
Our theoretical analysis shows that SODIPA is capable of finding an $\epsilon$-approximate second-order stationary point with a global iteration complexity of $O(\epsilon^{-3/2})$, provided that the barrier parameter is sufficiently small.
Numerical experiments on CUTEst test problems demonstrate that SODIPA algorithm achieves favorable performance compared with MATLAB’s built-in fmincon.}





\maketitle 
\section{Introduction}\label{sec1}
Nonlinearly inequality constrained optimization problems arise widely in many important fields such as economics, management and engineering \cite{Nocedal2006}. In this paper, we focus on the problems of the form 
\begin{subequations}\label{ori}
\begin{align}
\underset{x}{\text{minimize}} \quad &~ f(x) \\
\text{subject to} \quad &~ h(x)\leq0,
\end{align}
\end{subequations}
where $ f: \mathbf{R}^n \rightarrow \mathbf{R} $ and $ h: \mathbf{R}^n \rightarrow \mathbf{R}^m $ are smooth functions. 

Since the 1950s, a variety of effective numerical methods have been developed for inequality constrained optimization problems as formulated in \eqref{ori}. Originating from Karmarkar’s seminal work \cite{Karmarkar1984}, interior-point methods were originally proposed for linear programming and have been extensively generalized to nonlinear scenarios. Over the past three decades, interior-point methods have become one of the most powerful approaches for large-scale nonlinear inequality constrained optimization and have attracted continuous research attention \cite{Forsgren2002,Nemirovski2008,Nocedal2006,Plantenga1998,Dennis1998,Tseng2002}. 
A variety of interior-point variants have been successively proposed. El-Bakry et al. systematically investigated primal-dual interior-point methods, extended this framework to general nonlinear programming, and established the theory of global convergence and local Q-quadratic convergence \cite{El-Bakry1996}.
Vanderbei and Shanno \cite{Vanderbei1999} described an interior-point algorithm for nonconvex nonlinear programming, which directly extends classical interior-point methods for linear and quadratic programming. 
In 1999, Byrd et al. \cite{Byrd1999} combined SQP and trust-region techniques within a barrier framework for problems with equality and inequality constraints, offering both primal and primal-dual variants. In a subsequent work, Byrd, Gilbert and Nocedal \cite{Byrd2000} further analyzed this interior-point trust-region framework and proposed a primal trust-region method for nonlinear inequality constrained optimization, establishing rigorous global convergence properties.
Waltz et al. \cite{Waltz2006} proposed an adaptive interior-point framework that combines line search and trust-region strategies, achieving higher robustness and efficiency than pure line-search or pure trust-region interior approaches.
For large-scale continuous optimization, Curtis et al. \cite{Curtis2010} developed a matrix-free line-search interior-point algorithm, which extended inexact Newton methods for equality constraints to handle inequality constrained problems. 
Most existing interior-point variants reviewed above are essentially second-order methods that exploit second-order information. In contrast to first-order methods, second-order methods utilize curvature information to attain faster convergence rates and escape saddle points more robustly \cite{Nesterov2006,Cartis20111,Cartis20112,Jiang2022,Cartis2026,Cartis20261,Nesterov2021}.
Recently, based on homogenization and eigenvalue techniques \cite{Sturm2003,Ye2003,Adachi2017,jia2022,lieder2020}, Zhang et al. \cite{zhang2025} proposed a homogeneous second-order descent method (HSODM), distinct from cubic regularization methods, for solving general unconstrained optimization problems.
HSODM transforms the core computation from solving the traditional Newton linear system into a minimum eigenvalue problem, which effectively alleviates the high computational cost caused by Newton system iterations. Theoretical analysis further shows that HSODM achieves global iteration complexity of $O(\epsilon^{-2/3})$ for finding an $\epsilon$-approximate second-order stationary point. Although HSODM was originally developed for unconstrained optimization, its favorable theoretical properties enable its extension to constrained problems.

Given the efficiency and robustness of HSODM for unconstrained optimization, we integrated it with the affine interior-point method in our prior work to solve nonlinear optimization problems with bound constraints \cite{pei2026}. It can find an $\epsilon$-approximate second-order stationary point for bound-constrained optimization problems with the same iteration complexity and converges locally at a superlinear rate under mild conditions. This motivates us to develop new algorithms to solve general nonlinear inequality constrained optimization problems. In this paper, we aim to propose a Second-Order Descent Interior-Point Algorithm (SODIPA) for solving problem \eqref{ori}. Following the core strategy of interior-point frameworks, we first focus on solving the barrier problem associated with the original problem \eqref{ori}. By analogy with sequential quadratic programming (SQP) methods, we solve a quadratic program at each iteration. Then, we adopt the composite-step approach \cite{Lubkoll2017} to decompose the trial step into a normal step that reduces constraint violation and a tangential step that provides sufficient descent for the local model. For the computation of the tangential step, we employ the reduced Hessian technique to convert the linearly constrained subproblem into an unconstrained optimization formulation. This allows us to apply the homogenization technique to construct the ordinary homogeneous model (OHM), wherein the tangential step is computed by solving a corresponding eigenvalue problem. After generating the trial step, we perform a line search to determine a proper step size for achieving sufficient descent of the exact penalty function. Meanwhile, the barrier fraction rule is incorporated to prevent slack variables from prematurely approaching the boundary. Under standard assumptions, we prove that the algorithm is capable of finding an approximate second-order stationary point of the problem \eqref{ori} and establish the associated iteration complexity bound when the barrier parameter is sufficiently small. Finally, preliminary numerical experiments and comparison results are reported to demonstrate the performance of the proposed algorithm.

The presentation of the paper is organized as follows. Section \ref{sec2} presents the construction of the SODIPA algorithm. The global convergence properties of the proposed method are established in Section \ref{sec3}. Section \ref{sec4} reports numerical results to illustrate the practical behavior of a preliminary implementation of our algorithm. Concluding remarks are given in Section \ref{sec5}.

\subsection{Notations}\label{sec1.1}
In this subsection, we introduce the notations throughout this paper.

$\| \cdot \|$ denotes the standard Euclidean norm on $\mathbf{R}^n$ for vectors, and for a matrix $A \in \mathbf{R}^{n \times m}$, $\|A\|$ stands for the spectral norm. The inner product of vectors $x,y\in \mathbf{R}^n$ is denoted by $x^T y$. 

For vector-related notations, $x^{(i)}$ represents the $i$-th component of vector $x$. The notation $[a;b]$ denotes the vertical concatenation of scalars or arrays. For a scalar $a$, we define $a^{+}:=\max\{0,a\}$, and for a vector $x$, $x^{+}$ is defined component-wise by $(x^{+})^{(i)}=(x^{(i)})^{+}$.

We adopt the standard order notations $O$, $\Omega$ in their usual sense. For two quantities $A$ and $B$, we write $A = O(B)$ if there exists a positive constant $c$ such that $A \leq c B$. Similarly, $A = \Omega(B)$ means that $A \geq c B$ for some positive constant $c$. In addition, $\widetilde{O}(\cdot )$ represents $O(\cdot)$ with logarithmic terms omitted.

$ \lceil \cdot \rceil$ in this paper denotes the ceiling function.

\section{Construction of the SODIPA Algorithm}\label{sec2}

In this section, we describe the development of SODIPA in detail. 
Based on the concept of the interior-point method \cite{Gonzaga1992,Lustig1994,Wright1992,Byrd2000}, we associate with \eqref{ori} the following barrier problem in the variables $x$ and $y$
\begin{subequations}\label{barr}
\begin{align}
\underset{x,y}{\text{minimize}} \quad &~ f(x)-\mu \sum^m_{i=1}\ln y^{(i)} \\
\text{subject to} \quad &~ h(x)+y=0,\label{barr.1}
\end{align}
\end{subequations}
where the barrier parameter $\mu $ is strictly positive and where the vector of slack variables $y=(y^{(1)},\cdots, y^{(m)})^T $ is implicitly assumed to be positive.

The Lagrangian of problem \eqref{barr} is
\begin{equation}\label{lag}
L(x,y,\lambda) :=f(x)-\mu \sum^m_{i=1}\ln y^{(i)}+\lambda^T (h(x)+y),
\end{equation}
where $\lambda \in \mathbf{R}^m $ is the Lagrange multiplier. At an optimal solution $
\begin{pmatrix}
  x \\
  y 
\end{pmatrix}$ of problem \eqref{barr} we have
\begin{subequations}\label{Lagrad}
\begin{align}
\nabla_x L(x,y,\lambda)&=g(x)+A(x)\lambda=0, \\
\nabla_y L(x,y,\lambda)&=-\mu Y^{-1}e+\lambda=0, \label{Lagrad2}
\end{align}
\end{subequations}
where
\begin{equation}\label{Ax}
g(x):=\nabla f(x) \quad \text{and} \quad   A(x):= \left( \nabla h^{(1)} (x),\cdots, \nabla h^{(m)} (x) \right) \nonumber
\end{equation}
represents the matrix of constraint gradients, and
\begin{equation}
Y:=
\begin{pmatrix}
  y^{(1)} &   &   \\
    & \ddots &   \\
    &   &  y^{(m)} 
\end{pmatrix},
e:=
\begin{pmatrix}
  1 \\
  \vdots \\
  1 
\end{pmatrix}. \nonumber
\end{equation}
Assume $A(x)$ has column full rank.

We define
\begin{equation}\label{zvarphi}
\varphi(z):=f(x)-\mu \sum^m_{i=1}\ln y^{(i)}, c(z):=h(x)+y,
\end{equation}
where 
\begin{equation}
z:=
\begin{pmatrix}
  x \\
  y 
\end{pmatrix}. \nonumber
\end{equation}
The barrier problem (\ref{barr}) can be rewritten as 
\begin{subequations}\label{rebarr}
\begin{align}
\underset{z}{\text{minimize}} \quad &~ \varphi (z) \\
\text{subject to} \quad &~  c(z)=0.
\end{align}
\end{subequations}


\subsection{Solving Barrier Problems}\label{Solving barrier problems}
Unlike linearly constrained Lagrangian methods, which are
effective when most of the constraints are linear, SQP method show their strength when
solving problems with significant nonlinearities in the constraints \cite{Nocedal2006}. Therefore, we apply the SQP method \cite{Fletcher1987,Gill1981} to problem \eqref{rebarr}. At an iterate $z_k$, we generate a displacement
\begin{equation}
d_k=
\begin{pmatrix}
  d_x \\
  d_y
\end{pmatrix} \nonumber
\end{equation}
by solving the quadratic program
\begin{subequations}\label{rebarrsqp}
\begin{align}
\underset{d}{\text{minimize}} \quad &~ \nabla \varphi( z_k )^T d +\frac{1}{2}d^T W_k d\\
\text{subject to} \quad &~ \hat{A}(z_k)^T d + c(z_k)=0,
\end{align} 
\end{subequations}
where $ W_k:=W(x_k) $ represents the Hessian of the Lagrangian with respect to $ z_k $ for the barrier problem \eqref{rebarr}, and 
\begin{align}\label{Ahat}
\hat{A}(z_k)^T&:=
\begin{pmatrix}
  A(x_k)^T & I 
\end{pmatrix}
\end{align}
is the Jacobian of $c(z)$ at $z_k$.

Note that \eqref{rebarr} is is equivalent to \eqref{barr}. Consequently, it follows from \eqref{Lagrad} that
\begin{equation}\label{W}
W_k = \nabla^2_{zz} L(x_k,y_k,\lambda_k)=
\begin{pmatrix}
  \nabla^2_{xx} L(x_k,y_k,\lambda_k) & 0 \\
  0 & \mu Y_k^{-2} 
\end{pmatrix}.
\end{equation}
For the subsequent analysis, we will use $B(x)$ to denote $\nabla^2_{xx} L(x ,y ,\lambda)$
We do not address subproblem \eqref{rebarrsqp} directly. We employ the composite-step method to decompose the trial step $d_k$ into a normal step $n_k$ and a tangential step $t_k$, i.e.,
\begin{equation}\label{dcomposite}
d_k =   n_k + t_k, 
\end{equation}
where 
\begin{equation}\label{ntcompo}
n_k = 
\begin{pmatrix}
    n_x \\
    n_y
\end{pmatrix},
t_k = 
\begin{pmatrix}
    t_x  \\
    t_y
\end{pmatrix} 
\end{equation}
both have the same blocks as $z_k$.
The main role of the normal step is to improve the feasibility of iteration $z_{k+1}$ and the tangential step is used to provide sufficient descent. 

Then, we (approximately) solve the following problem
\begin{equation}\label{norm1}
\underset{n}{\text{minimize}} \quad \frac{1}{2} \|\hat{A}(z_k)^T n + c(z_k)\|^2 
\end{equation}
to get a normal step 
$n_k= \begin{pmatrix}
    n_x \\
    n_y 
\end{pmatrix}$.

Then the tangential step $t_k$ is computed by 
solving the following modification of problem \eqref{rebarrsqp}.
\begin{subequations}\label{tang1}
\begin{align}
\underset{t}{\text{minimize}} \quad &~ \nabla \varphi(z_k)^T (n_k+t)+ \cfrac{1}{2}(n_k+t)^T W_k (n_k+t)\\
\text{subject to} \quad &~ \hat{A}(z_k)^T (n_k+t)  = \hat{A}(z_k)^T n_k ,
\end{align}
\end{subequations}
We shall discuss how to obtain $n_k$ and $t_k$ in detail in the following part.

\subsubsection{Computation of Normal Step}
\noindent We first rewrite the normal problem \eqref{norm1} by \eqref{zvarphi}, \eqref{Ahat} and \eqref{ntcompo} as follows 
\begin{equation}\label{norm3}
\underset{n}{\text{minimize}} \quad  \frac{1}{2} \|h_k+ y_k + A_k^T n_x + n_y\|^2\\
\end{equation}
where $ A_k := A(x_k) $, $h_k := h(x_k) $.


Introduce variables 
\begin{equation*}
  u_x:= n_x, \quad u_y=Y_k^{-1}n_y,
\end{equation*}
which implies that
\begin{equation}\label{uknk}
u_k=
\begin{pmatrix}
u_x\\
u_y
\end{pmatrix}
=
\begin{pmatrix}
n_x\\
Y_k^{-1}n_y
\end{pmatrix}
=D_kn_k.
\end{equation}
where
\begin{equation}\label{Dk}
D_k:=\begin{pmatrix}
I & 0\\
0 & Y_k^{-1}
\end{pmatrix}.
\end{equation}
Future, $u_k$ is the solution of 
  \begin{equation}\label{normu}
\underset{u}{\text{minimize}} \quad (h_k+g_k)^T
\begin{pmatrix}
  A_k^T & Y_k 
\end{pmatrix} u 
  +  \frac{1}{2} u^T 
  \begin{pmatrix}
    A_k A_k^T & A_k Y_k \\
    Y_k A_k^T & Y_k^2 
  \end{pmatrix}
  u 
\end{equation}
which omit the constant term in problem \eqref{norm3}.
 
The solution $u_k$ lies in the range space of 
\begin{equation}\label{range}
\binom{A_k}{Y_k}.
\end{equation}
In fact, the sufficient condition for $u_k$ to be a globally optimal solution of problem \eqref{normu} is  
\begin{equation*}\label{optcon1}
\begin{pmatrix}
  A_k  \\
  Y_k
\end{pmatrix}
\begin{pmatrix}
  A_k^T & Y_k\\
\end{pmatrix}
u_k= -
\begin{pmatrix}
  A_k  \\
  Y_k
\end{pmatrix}
(h_k+y_k) ,
\end{equation*}

then 
\begin{equation}\label{u}
 u_k = -
 \begin{pmatrix}
  A_k \\
  Y_k
 \end{pmatrix}
 \left[
  \begin{pmatrix}
  A_k^T & Y_k
 \end{pmatrix}
  \begin{pmatrix}
  A_k \\
  Y_k
 \end{pmatrix}
 \right]^{-1} (h_k+y_k)
\end{equation}
is a solution, 
and it is obviously within the range space of (\ref{range}). 

Let $ N_k $ be a matrix whose columns form an orthogonal basis of the null space of $
\begin{pmatrix}   
A_k^T & I_k
\end{pmatrix}$. 
Then $\begin{pmatrix}   
A_k^T & I_k
\end{pmatrix} N_k = 0 $ 
and hence
\begin{equation}\label{nullN}
\begin{pmatrix}   
A_k^T & Y_k
\end{pmatrix} D_k N_k = 0. 
\end{equation}



For the analysis of this paper, it is sufficient to impose the following milder condition.
\\[0.5pt] 

(a) Range Space Condition.

 The (approximate) solution $n_k$ of the normal problem \eqref{norm3} must follow the given form
\begin{equation}\label{ranspacon}
 n_k =
 \begin{pmatrix}
  A_k \\
  Y_k^2
 \end{pmatrix}\omega_k
\end{equation}
for some vector $\omega_k \in \mathbf{R}^m $, whenever problem \eqref{norm3} possesses an optimal solution of that form.
\\[0.5pt] 

The other condition on the normal step is related with sufficient reduction in the objective of problem \eqref{norm3}, which is a classical condition. We require that the reduction be comparable to the reduction obtained by minimizing along the steepest descent direction $u_k^c$ in $u$. 
\begin{equation}\label{ukc}
 u_k^c := -
 \begin{pmatrix}
  A_k \\
  Y_k
 \end{pmatrix}(h_k+y_k)
\end{equation}
is the gradient of the objective function at $u = 0$ as stated in problem \eqref{normu}.
 
By substituting the original variables, we obtain the vector
\begin{equation}
 n_k^c := -
 \begin{pmatrix}
  A_k \\
  Y_k^2
 \end{pmatrix}(h_k+y_k).\nonumber
\end{equation}
We consider the reduction in the objective of problem \eqref{norm3} by a step $n_k = 
\begin{pmatrix}
  n_x \\
  n_y
\end{pmatrix}$ as the normal predicted reduction:
\begin{equation}\label{npred}
 \text{npred}_k(n_k):= \left\| h_k+y_k \right\| - \left\| h_k+y_k+A_k^T n_x +n_y\right\|,
\end{equation}
and we require such a reduction to meet the following condition.
\\[0.5pt] 

(b) Normal Cauchy Decrease Condition. 

The (approximate) solution $n_k$ of the normal problem \eqref{norm3} must satisfy
\begin{equation}\label{NCauchycon}
  \text{npred}_k(n_k) \geq \gamma_n \text{npred}_k(\beta_k^c n_k^c)
\end{equation}
for some constant $\gamma_n > 0$, 
where $\beta_k^c$ solves the problem\\
\begin{equation}\label{NCauchypoi}
\underset{\beta \geq 0}{\text{minimize}} \quad  \cfrac{1}{2} \| h_k+ y_k + \beta(A_k^T n_x^c + n_y^c)\|^2\\
\end{equation}
where $n_k^c := \begin{pmatrix}
                 n_x^c \\
                 n_y^c 
               \end{pmatrix}$ with the same blocks as $z_k$.
\\[0.5pt] 

Note that, since $ \beta = 0 $ is a feasible solution to problem \eqref{NCauchypoi}, it is evident from \eqref{NCauchycon} that
\begin{equation}\label{npred0}
 \text{npred}_k (n_k) \geq 0.
\end{equation}

\subsubsection{Computation of Tangential Step}
\noindent At an iterate $
\begin{pmatrix}
  x_k \\
  y_k
\end{pmatrix}$, the tangential problem \eqref{tang1} can be expressed as
\begin{subequations}\label{tang3}
\begin{align}
\underset{d}{\text{minimize}} \quad &~g_k^T d_x - \mu e^T Y_k^{-1} d_y +\frac{1}{2}d_x^T B_k d_x +\frac{1}{2} \mu d_y^T Y_k^{-2} d_y  \label{tang3.1}\\
\text{subject to} \quad &~A_k^T d_x +d_y =A_k^T n_x +n_y, \label{tang3.2}
\end{align}
\end{subequations}
where $B_k:=B(x_k)$, $ g_k:= \nabla f(x_k)$ and $n_k$ is the (approximate) solution to problem \eqref{norm3}.

Set $ d = n_k + t $ with $t = 
\begin{pmatrix}
  t_x \\
  t_y
\end{pmatrix}$, where $t$ is a tangential step to obtain sufficient reduction of the objective function's model. 
Then, problem \eqref{tang3} can be written as follows. 
\begin{subequations}\label{tang4}
\begin{align}
\underset{t}{\text{minimize}} \quad &~\left(g_k + B_k n_x\right)^T t_x  +\frac{1}{2} t_x^T B_k t_x \nonumber \\
&~- \mu \left(e^T Y^{-1}_k t_y - n_y^T Y_k^{-2} t_y -\frac{1}{2} t_y^T Y^{-2}_k t_y \right) \\
\text{subject to} \quad &~A_k^T t_x +t_y =0.
\end{align}
\end{subequations}

To simplify the above expression, we define
\begin{equation}\label{defhatt}
  \hat{t} := 
  \begin{pmatrix}
    t_x \\
    \hat{t}_y 
  \end{pmatrix}
  =
  \begin{pmatrix}
    t_x \\
    Y_k^{-1} t_y 
  \end{pmatrix} = D_k t,
\end{equation}
\begin{equation}\label{defgk}
  \bar{g}_k :=
  \begin{pmatrix}
    g_k + B_k n_x \\
    -\mu ( e - Y_k^{-1} n_y )  
  \end{pmatrix}, 
\end{equation}
and
\begin{equation}\label{defMk}
  M_k :=
  \begin{pmatrix}
    B_k & 0 \\
    0 & \mu I 
  \end{pmatrix}.
\end{equation}
From \eqref{defhatt}, \eqref{defgk} and \eqref{defMk}, problem \eqref{tang4} can be expressed in a simplified form as 
\begin{subequations}\label{tanghatt}
\begin{align}
\underset{t}{\text{minimize}} \quad &~
   \bar{g}_k^T \hat{t} + \frac{1}{2} \hat{t}^T   M_k \hat{t}\\
\text{subject to} \quad &~A_k^T t_x + Y_k \hat{t}_y =0.  \label{eqcon} 
\end{align}
\end{subequations}
Equation \eqref{eqcon} shows that $ \hat{t} $ lies in the null space of 
$\begin{pmatrix}
  A_k^T & Y_k
\end{pmatrix}$.
Thus,
\begin{equation}\label{tN}
  \hat{t} =D_k N_k p= \hat{N}_k p =
  \begin{pmatrix}
        N_x \\
    \hat{N}_y
  \end{pmatrix} 
  p = 
  \begin{pmatrix}
   N_x \\
    Y_k^{-1} N_y
  \end{pmatrix} p ,
\end{equation}
where $p \in \mathbf{R}^n$, and 
$N_k =
\begin{pmatrix}
    N_x \\
    N_y 
  \end{pmatrix}$ with $N_x \in \mathbf{R}^{n \times n}$ and $N_y \in \mathbf{R}^{m \times n}$.


From \eqref{nullN}, $ D_k N_k $ is a null space basis matrix of 
$\begin{pmatrix}   
A_k^T & Y_k
\end{pmatrix}$ 
which implies that
\begin{equation*}
\begin{pmatrix}   
A_k^T & Y_k
\end{pmatrix} \hat{N}_k = 0,
\end{equation*}
then 
\begin{equation*}
\begin{pmatrix}   
A_k^T & Y_k
\end{pmatrix} \hat{t}
=
\begin{pmatrix}   
A_k^T & Y_k
\end{pmatrix} \hat{N}_k p_k=0.
\end{equation*}
Thus, the tangential subproblem \eqref{tanghatt} is equivalent to the following problem
\begin{equation}\label{tang5}
\underset{p}{\text{minimize}} \quad 
 (\bar{g}_k^N)^T p + \frac{1}{2} p^TM_k^N p,
\end{equation}
where $\bar{g}_k^N:= \hat{N}_k ^T \bar{g}_k$, $M_k^N:=\hat{N}_k^TM_k\hat{N}_k$. This has the form of an quadratic subproblem for unconstrained optimization. 

Inspired by HSODM in reference \cite{zhang2025}, we apply homogenization technique for \eqref{tang5} at
$\begin{pmatrix}
  x_k \\
  y_k
\end{pmatrix}$, similar to \cite{Sturm2003,Ye2003}. Let $p:=v/s$.
\begin{align}\label{qicihua}
s^2\left(\bar{g}_k^N({v/s}) + \frac{1}{2} ({v/s})^T M_k^N ({v/s}) -  \delta\right) &=s\cdot\bar{g}_k^N v + \frac{1}{2} v^T M_k^N v -  \delta s^2  \nonumber\\ 
&=\frac{1}{2} 
\begin{bmatrix}
 v \\ s                 
\end{bmatrix}^T
F_k
\begin{bmatrix}
v \\ s
\end{bmatrix},
\end{align}
where
\begin{align}\label{Fk}
 F_k := 
 \begin{bmatrix}
                                     M_k^N   & \bar{g}_k^N     \\
                                    (\bar{g}_k^N)^T & -2\delta
 \end{bmatrix}.
\end{align} \\
The homogenized quadratic model \eqref{qicihua} becomes equivalent to the $s^2$ scaled version of the subproblem \eqref{tang5}, where the equivalence is valid up to a constant. 

Similar to \cite{zhang2025}, a ball constraint $\|[v;s]\|\le 1$ is added to model \eqref{qicihua} to obtain the following Ordinary Homogeneous Model (OHM) at iterate 
$\begin{pmatrix}
  x_k \\
  y_k
\end{pmatrix}$.
\begin{equation}
    \label{hsodm.subproblem}
    \begin{aligned}
        \min_{\|[v; s]\| \le 1}
        \psi_k(v, s; \delta) := ~ \begin{bmatrix}
        v \\ s
    \end{bmatrix}^T
    \begin{bmatrix}
        M_k^N   & \bar{g}_k^N   \\
       (\bar{g}_k^N)^T  & -2\delta
    \end{bmatrix}
    \begin{bmatrix}
        v \\ s
    \end{bmatrix},~ v\in \mathbb{R}^n, s \in \mathbb{R},
    \end{aligned}
\end{equation}
where $\delta \geq 0$ is a predefined constant.

Denote the optimal solution of problem \eqref{hsodm.subproblem} as $[v_k; s_k]$. In fact, subproblem \eqref{hsodm.subproblem} is an eigenvalue problem in which $[v_k; s_k]$ is the eigenvector corresponding to the smallest eigenvalue of matrix $F_k$.


We define the tangential predicted reduction 
as the change in the objective function of problem \eqref{tang4} from $0$ to $t_k$,
\begin{eqnarray}\label{tpred}
 &\text{tpred}_k(t_k) := &
  - \left( g_k + B_k n_x\right)^T t_x  -\frac{1}{2} t_x^T B_k t_x \nonumber\\
&&+ \mu \left(e^T Y^{-1}_k t_y - n_y^T Y_k^{-2} t_y -\frac{1}{2} t_y^T Y^{-2}_k t_y \right).
\end{eqnarray}

\subsection{Description of the Algorithm}\label{Description of the Algorithm}
In this section, we discuss in detail the important aspects of the algorithm.
\subsubsection{Merit Function}
We now consider whether the trial step $d$ computed from \eqref{rebarrsqp} should be accepted, and for this reason we introduce a merit function for the barrier problem \eqref{barr} (Note that our purpose at this stage is to solve the barrier problem for a fixed value of the barrier parameter $\mu$). Following the work of Byrd and Omojokun, we define the merit function as
\begin{equation}\label{mer1}
  \phi(z_k;\pi) := \varphi(z_k)+\pi \|c(z_k)\| , \nonumber
\end{equation}
where $\pi > 0$ is a penalty parameter. It can also be represented as
\begin{equation}\label{mer2}
  \phi(x_k, y_k; \pi)= f_k- \mu \sum^m_{i=1}\ln y_k^{(i)} + \pi \|h_k+y_k\|, \nonumber
\end{equation}
where $f_k:=f(x_k)$.

We construct a model $m_k$ of $\phi(\cdot, \cdot; \pi)$ around an iterate $ 
\begin{pmatrix}
x_k\\
y_k
\end{pmatrix}$ 
using \eqref{tang3.1} and a linear approximation of the constraints in \eqref{barr.1},
\begin{equation}\label{mmodel}
  \begin{aligned}
    m_k(d_k) := &~ f_k+ g_k^T d_x + \frac{1}{2}d_x^T B_k d_x + \pi_k\| h_k+ y_k+ A_k^T d_x + d_y\|\\
    &~ - \mu \left( \sum^m_{i=1}\ln y_k^{(i)}+ e^T Y_k^{-1} d_y -\frac{1}{2} d_y^T Y_k^{-2} d_y  \right).
  \end{aligned}
\end{equation}\\

Then, we define the predicted reduction in the merit function $\phi$ to represent the change in model $m_k$ generated by a step $d_k$
\begin{equation}\label{pred}
 \begin{aligned}
  \text{pred}_k(d_k):
  &=- g_k^T d_x - \frac{1}{2}d_x^T B_k d_x
  + \mu \left( e^T Y_k^{-1} d_y -\frac{1}{2} d_y^T Y_k^{-2}d_y  \right)\\
  &~ +\pi_k \left(\| h_k+ y_k \|- \| h_k+ y_k+ A_k^T d_x + d_y\| \right).
 \end{aligned}
\end{equation}\\
By substituting $
\begin{pmatrix}
d_x  \\
d_y
\end{pmatrix}$ =$
\begin{pmatrix}
n_x +n_y  \\
t_x +t_y 
\end{pmatrix}$
into \eqref{pred}, the total predicted reduction becomes
\begin{equation}\label{repred1}
  \begin{aligned}
  \text{pred}_k (d_k) = 
  &~ - g_k^T n_x  - \frac{1}{2}n_x ^T B_k n_x  - \left( g_k +B_k n_x  \right)^T t_x   \\
  &~ - \frac{1}{2}t_x ^T B_k t_x   + \mu \left( e^T Y_k^{-1} n_y  -\frac{1}{2} n_y ^T Y_k^{-2} n_y  \right) \\
  &~ + \mu \left( e^T Y_k^{-1} n_y  - n_y ^T Y_k^{-2} t_y  -\frac{1}{2} t_y ^T Y_k^{-2} t_y   \right)\\
  &~ +\pi_k \left(\| h_k+ y_k \| - \| h_k+ y_k+ A_k^T n_x  + n_y  \|  \right).
  \end{aligned}\nonumber
\end{equation}
Then, using
the definitions (\ref{npred}) and (\ref{tpred}) of the normal and tangential predicted reductions, respectively, the above equation can be rewritten as follows,
\begin{equation}\label{repred2}
\text{pred}_k (d_k ) = \text{tpred}_k (t_k )   + \pi_k  \text{npred}_k (n_k) + \chi_k,
\end{equation}
where 
\begin{equation}\label{chi}
\chi_k= - g_k^T n_x  - \frac{1}{2}n_x ^T B_k n_x + \mu \left( e^T Y_k^{-1} n_y -\frac{1}{2} n_y^T Y_k^{-2} n_y  \right).
\end{equation}
In order to achieve a satisfactory decrease, we require that
\begin{equation}\label{penapara}
  \text{pred}_k(d_k) \geq \rho \pi_k \text{npred}_k (n_k)
\end{equation}
for some $ \rho\in (0,1) $ and $ \pi_k $ is sufficiently large. 

If $ \text{npred}_k (n_k) = 0 $, then by \eqref{npred} we obtain $n_k=0$, which implies that $\chi_k=0$. The nonnegative property of $ \text{tpred}_k (t_k) $ can be obtained in the following Lemma \ref{tpredbound}. Thus, \eqref{penapara} holds naturally.
Conversely, if $ \text{npred}_k (n_k) > 0 $, (\ref{penapara}) holds when
\begin{equation}\label{sigmatrial}
  \begin{aligned}
    \pi_k \geq
    -\frac{\text{tpred}_k (t_k) + \chi_k }{( 1 - \rho ) \; \text{npred}_k (n_k) }=:\pi_k^{\text{trial}},
  \end{aligned}
\end{equation}
where $\pi_k^{\text{trial}}$ is defined as the smallest value to satisfy the \eqref{penapara}. 
Then penalty parameter $ \pi_k $ is updated by
\begin{equation}\label{nugengxin}
  \pi_k =\left\{
  \begin{array}{rcl}
  &\pi_{k-1},                         & {\text{if} \; \pi_k^{\text{trial}} \leq \pi_{k-1}},\\
  &\text{max}\{\pi_k^{\text{trial}}, 1.5\pi_{k-1}\},& {\text{otherwise}.}
\end{array} 
\right.
\end{equation}

\subsubsection{Line search}
After obtaining the search direction $d_k=
\begin{pmatrix}
  d_x \\
  d_y
\end{pmatrix}$, we compute the new iterate $
\begin{pmatrix}
  x_{k+1} \\
  y_{k+1}
\end{pmatrix}$ as follows
\begin{equation}\label{new iterate}
  x_{k+1}:= x_k+\alpha_kd_x, \quad y_{k+1}:= y_k+\alpha_kd_y.
\end{equation}
The $\alpha_k$ is computed in two stages. First we compute 
\begin{equation}\label{akmax}
\alpha_k^{\text{max}} := \max \{ \alpha \in (0, 1]: y+\ \alpha d_y \geq (1-\tau)y \},
\end{equation}
with $\tau \in (0,1)$ and typically close to one. The condition \eqref{akmax}, called the fraction to the boundary rule, prevents the variable values $y$ from approaching their lower bounds of zero too quickly. Then, the algorithm performs a backtracking line search that computes 
\begin{equation*}\label{ak}
  \alpha_k \in (0,\alpha_k^{\text{max}}],
\end{equation*}
providing sufficient decrease in a merit function.

Denote $D \phi_k (x_k,y_k;d_k)$ as the directional derivative of $\phi$ at $
\begin{pmatrix}
x_k \\
y_k
\end{pmatrix}$
along $
\begin{pmatrix}
d_x\\
d_y
\end{pmatrix}$, a basic sufficient decrease requirement for $\alpha_k\in(0,1]$ is given by Armijo condition
\begin{equation}\label{orgArm}
\phi(x_k+\alpha_k d_x,y_k+\alpha_k d_y;\pi_k)-\phi(x_k,y_k;\pi_k) \leq \eta \alpha_kD \phi_k (x_k,y_k;d_k)+
 \frac{\eta}{2}\alpha_kd_x^T B_k d_x
\end{equation}
for a constant $\eta \in(0,1)$. As shown in Lemma \ref{ddbound} below, the expression $-\eta \alpha_k \text{pred}_k (d_k)$ is an upper bound for the right-hand side of the above inequality. Since $D \phi_k (x_k,y_k;d_k)$ in \eqref{orgArm} is not easily computed, the descent condition adopted in the algorithm to determine a trial step is given as follows:
\begin{equation}\label{decrease2}
\phi(x_k+\alpha_k d_x,y_k+\alpha_k d_y;\pi_k)-\phi(x_k,y_k;\pi_k) \leq -\eta \alpha_k \text{pred}_k (d_k).
\end{equation}

\subsubsection{Update of Lagrange multiplier}
Since the approach we used to approximate the solution of subproblem \eqref{rebarrsqp} fails to yield Lagrange multiplier estimates, we instead compute such multipliers via a least-squares strategy. As is done in some SQP methods \cite{boggs1995,fletcher2013}, which obtain least squares estimates based on the stationarity conditions at the current iterate, we choose the vector $\lambda$ that minimizes the Euclidean norm of \eqref{Lagrad}. This gives the formula
\begin{equation}\label{lambda}
\lambda_k ={\lambda}^{\text{LS}}(x_k,y_k,\lambda_k)
= -\left[  
\begin{pmatrix}
 A(x_k)^T & Y_k
\end{pmatrix}
\begin{pmatrix}
 A(x_k) \\
 Y_k
\end{pmatrix}
  \right]^{-1} 
\begin{pmatrix}
 A(x_k)^T & Y_k
\end{pmatrix} 
\begin{pmatrix}
 \nabla f(x_k) \\
 -\mu e
\end{pmatrix}.
\end{equation} 
It is important to note that the multiplier estimates $\lambda_k$ generated by this method may not always be positive. If $i$-th component of $\lambda_k$ is not positive, we redefine it as
\begin{equation}\label{lambposi}
  \lambda_k^{(i)} = \min\left\{ 10^{-3}, \mu_k^{(i)}/y_k^{(i)} \right\}.
\end{equation}

\subsubsection{Update of barrier parameter and stopping test}
The sequence of barrier parameters $\{\mu_k\}$ must converge to zero, and should do so quickly if possible. The rules for decreasing  $\mu$ have been studied in \cite{Dussault1995,Gould2001}, but they employ various parameters that can be difficult to select in practice. In contrast to early interior-point implementations, which used a fixed constant to decrease $\mu$, we use instead the following simple strategy for updating $\mu$. If the most recent barrier problem was solved in less than three iterations, we set
\begin{equation}\label{updatemu1}
\mu_{k+1}=\mu_k/100
\end{equation}
otherwise 
\begin{equation}\label{updatemu2}
\mu_{k+1}=\mu_k/5.
\end{equation}

The algorithm proposed in this paper aims to find a $\epsilon$-approximate second-order stationary point of the original problem \eqref{ori}, whose definition is given below.
\begin{definition}\label{definition3}
Given a tolerance level $\epsilon>0$, a point $x$ is called an $\epsilon$-approximate first-order stationary point $(\epsilon-FOSP)$ of problem \eqref{ori} if it together with some $\lambda \in \mathbf{R}^{n}$ satisfies
\begin{subequations}\label{def3}
 \begin{align} 
     & \left\|g(x) + A(x)\lambda \right\| \leq O(\epsilon), \\
      & (h^{(i)}(x))^+ \leq O(\epsilon),  \\
     & |\lambda^{(i)}h^{(i)}(x)| \leq O(\epsilon). 
     \end{align}                       
\end{subequations}
\end{definition}

\begin{definition}\label{definition4}
Given a tolerance level $\epsilon>0$, a point $x$ is called an $\epsilon$-approximate second-order stationary point $(\epsilon-SOSP)$ of problem \eqref{ori} if it together with some $\lambda \in \mathbf{R}^{n}$ satisfies \eqref{def3}  and additionally
\begin{subequations}\label{def4}
 \begin{align}
 \lambda_{\text{min}} \left(B(x)_{\mathcal{T}_{org}(x)}\right)  \geq \Omega(-\sqrt{\epsilon}),
 \end{align}
\end{subequations}
where $\mathcal{T}_{org}(x)$ is define as
\begin{equation*}
\mathcal{T}_{org}(x):=\left\{
w\in \mathbf{R}^{n} \mid 
A(x)^T w = 0 \right\}.
\end{equation*}
\end{definition}

Based on the aforementioned discussion, we present a complete description of SODIPA (see Algorithm \ref{Alg1}).
\begin{algorithm}[htbp]
\caption{SODIPA for nonlinear inequality constrained optimization}\label{Alg1}
\renewcommand{\algorithmicrequire}{\textbf{Input:}}
\renewcommand{\algorithmicensure}{\textbf{Output:}}
\begin{algorithmic}
\REQUIRE Initial iterates $x_0,y_0$, Lagrange multiplier $ \lambda_0$, 
penalty parameter $\pi_0 > 0$ and barrier parameter $ \mu_0 > 0$. Set $\nu \in (0,1/2)$, $\Delta=$

\STATE Set $k = 0$, $l = 0$
\WHILE{\eqref{def3} and \eqref{def4} are not satisfied}
    \WHILE{True}
        \STATE Compute $n_k = \begin{pmatrix} n_x \\ n_y \end{pmatrix}$ by solving problem \eqref{normu} and \eqref{uknk}
        \STATE Compute $[v_k; s_k]$ by solving subproblem \eqref{hsodm.subproblem}
        
        \IF{$|s_k| > \sqrt{\dfrac{1}{1+\Delta^2}}$}
            \STATE Set $p_k = v_k / s_k$, compute $t_k = \begin{pmatrix} t_x \\ t_y \end{pmatrix}$ by \eqref{defhatt} and \eqref{tN}
            \STATE Compute $d_k = n_k + t_k$, then set $\alpha_k=\alpha_k^{\text{max}}$
        \ELSE
            \IF{$|s_k| \geq \nu$}
                \STATE Set $p_k = v_k / s_k$
            \ELSE
                \STATE Set $p_k = \text{sign}\left((-\bar{g}_k^N)^T v_k\right) \cdot v_k$
            \ENDIF
            
            \STATE Compute $t_k = \begin{pmatrix} t_x \\ t_y \end{pmatrix}$ by \eqref{defhatt} and \eqref{tN}, then $d_k = n_k + t_k$
            
            \STATE Compute $\alpha_k^{\text{max}}$ by \eqref{akmax}
            \STATE Set $j = 0$, $\alpha_{k,j} = \alpha_k^{\text{max}}$
            \WHILE{True}
                \STATE Compute $\Delta \phi = \phi(x_k+\alpha_{k,j}d_x, y_k+\alpha_{k,j}d_y; \pi_k) - \phi(x_k, y_k; \pi_k)$
                \IF{$\Delta \phi \leq -\eta \alpha_{k,j} \text{pred}_k (d_k)$}
                    \STATE Set $\alpha_k = \alpha_{k,j}$
                    \STATE \textbf{BREAK}  
                \ENDIF
                \STATE Set $\alpha_{k,j+1} = \gamma \cdot \alpha_{k,j}$
                \STATE Set $j = j + 1$
            \ENDWHILE
        \ENDIF  

        \STATE Update $x_{k+1} = x_k + \alpha_k d_x$, $ y_{k+1} = y_k + \alpha_k d_y$        
        \STATE Update multiplier $\lambda_{k+1}$ by \eqref{lambda} and \eqref{lambposi}
        \STATE Compute $\pi_{k+1}^{\text{trial}}$ by \eqref{sigmatrial} and update penalty parameter $\pi_{k+1}$ from \eqref{nugengxin}
        \STATE Set $k = k + 1$
        \IF{$|s_k| > \sqrt{\dfrac{1}{1+\Delta^2}}$}
            \STATE \textbf{BREAK}
        \ENDIF
    \ENDWHILE  
    \STATE Update the barrier parameter $\mu_{l+1}$ by \eqref{updatemu1} and \eqref{updatemu2} so that $\mu_{l+1} < \mu_l$
    \STATE Set $l = l + 1$
\ENDWHILE  
\end{algorithmic}
\end{algorithm}

\section{Global Iteration Complexity Analysis}
\label{sec3}
In this section, we analyze the global behavior of SODIPA when applied to the barrier problem \eqref{barr} with a fixed $\mu$. We first introduce the assumptions regarding the problem and the iterative generation by SODIPA which are essential for establishing the main theoretical result of this section.
\\[11pt] 
\noindent \(\mathbf{(A1)}\) \quad The functions $f(x)$ and $h(x)$ are differentiable on an open convex set $\mathcal{X}$ containing all the iterates, and $g(x) $, $ h(x) $, $ A(x)$ and $B(x)$ are Lipschitz continuous on $\mathcal{X}$.
\\[9pt] 
\noindent \(\mathbf{(A2)}\) \quad  The iterate $ {x_k} $ forms an infinite sequence, the sequence $ \{ f_k \} $ is uniformly bounded below, and the sequences $ \{g_k\} $, $ \{h_k\} $, $ \{A_k\} $ and $ \{B_k\} $ are uniformly bounded.
\\[9pt]  
\noindent \(\mathbf{(A3)}\) \quad  
There exist two constants $\gamma_N, \gamma_D>0$ such that
\begin{equation}\label{Nkbou}
  \| N_k \| \leq \gamma_N \quad \text{and }  \quad \sigma_{\min} (N_k) \geq \gamma_N^{-1} \quad \text{and } \quad  \| D_k^{-1} \| \leq \gamma_D
\end{equation}
for all $k$, where $ \sigma_{\min} (N_k) $ denotes the smallest singular value of $ N_k $.
\\[9pt]
\noindent \(\mathbf{(A4)}\) \quad 
There exists a constant $\kappa_u>0$ such that
\begin{equation}\label{ukbound}
\|u_k\| \leq \kappa_u \|c(z_k)\|.
\end{equation}
\noindent \(\mathbf{(A5)}\) \quad 
$ \begin{pmatrix}   
A_k^T & Y_k
\end{pmatrix} $ has full rank, i.e., there exists a constant $\hat{\sigma}>0$  such that
\begin{equation} \label{minsv}
\sigma_{\min} \left(\begin{pmatrix}   
A_k^T & Y_k
\end{pmatrix}\right) \geq \hat{\sigma} .
\end{equation}



\subsection{Preliminary Results}
In this section, we present some preliminary analysis of the homogenized quadratic model. First, we analyze the relationship between the smallest eigenvalues of the $M_k^N$ and the aggregated matrix $F_k$, and the perturbation parameter $\delta$ in the following Lemma.
\begin{lemma}[Relationship between $\lambda_{\text{min}}(F_k)$, $\lambda_{\text{min}}(M_k^N)$ and $\delta$]
    \label{relationship}
    Let $\lambda_{\mathrm{min}}(M_k^N)$ and $\lambda_{\mathrm{min}}(F_k)$ be the smallest eigenvalue of $M_k^N$ and $F_k$ respectively. 
     Then $\lambda_{\mathrm{min}}(F_k) < -2\delta$ and $\lambda_{\mathrm{min}}(F_k) \leq \lambda_{\mathrm{min}}(M_k^N)$ hold.
\end{lemma}
\begin{proof}
From the definition of $F_k$ in \eqref{Fk} and the Cauchy interlace theorem in \cite{arlett1998}, we can immediately obtain $\lambda_{\text{min}}(F_k)  \leq \lambda_{\text{min}}(M_k^N) $.
Then we prove $\lambda_{\text{min}}(F_k) < -2\delta$, which is equivalent to prove that the matrix $F_k+2\delta I$ has a negative eigenvalue.

Let us consider the direction $\left[ -\zeta \bar{g}_k^N ; s \right]$, where $\zeta,s>0$. Define the following function of $\left( \zeta,s \right)$:
    \begin{equation*}
        \begin{aligned}
            f(\zeta,t)  :=& \begin{bmatrix}
                               -\zeta \bar{g}_k^N\\
                               s
                           \end{bmatrix}^T 
                           (F_k+2\delta I)
                            \begin{bmatrix}
                            -\zeta \bar{g}_k^N\\
                             s
                             \end{bmatrix},     \\
                         =&\begin{bmatrix}
                               -\zeta \bar{g}_k^N\\
                               s
                           \end{bmatrix}^T 
                         \begin{bmatrix}
                             M_k^N + 2\delta \cdot I  & \bar{g}_k^N \\
                             (\bar{g}_k^N)^T         & 0
                            \end{bmatrix}  
                         \begin{bmatrix}
                             -\zeta \bar{g}_k^N\\
                              s
                         \end{bmatrix},     \\                                    
                      =&\zeta^2 (\bar{g}_k^N)^T  (M_k^N+2\delta I) \bar{g}_k^N-2\zeta s \|\bar{g}_k^N\|^2.
        \end{aligned}
    \end{equation*}
    For any fixed $s>0$, we have
    \begin{equation*}
        f(0,s)=0 \quad  \text{and} \quad  \frac{\partial f(0,s)}{\partial \zeta}=-2s \|\bar{g}_k^N\|^2<0.
    \end{equation*}
    Therefore, for sufficiently small $\zeta>0$, it holds that $f(\zeta,s)<0$, which implies that $\left[ -\zeta \bar{g}_k^N; s \right]$ is a negative curvature. Hence, we prove statement $1$ by $\lambda_{\text{min}}(F_k)+2\delta<0 $.    
\end{proof}

In the following lemma, we characterize the optimal solution $[v_k; t_k]$ of problem \eqref{hsodm.subproblem} based on the optimality condition of the standard trust-region subproblem.
\begin{lemma}[Optimality condition]\label{optimality condition1}
    $[v_k; s_k]$ is the optimal solution of the subproblem \eqref{hsodm.subproblem} if and only if there exists a dual variable $\theta_k > 2\delta \geq 0$ such that
\begin{subequations}
    \begin{align}
        \label{optimality condition1.1}
                                    & \begin{bmatrix}
                                          M_k^N + \theta_k  I & \bar{g}_k^N        \\
                                           (\bar{g}_k^N)^T                 & -2\delta+\theta_k
                                      \end{bmatrix} \succeq 0, \\
        \label{optimality condition1.2}
                                    & \begin{bmatrix}
                                          M_k^N + \theta_k  I &\bar{g}_k^N             \\
                                           (\bar{g}_k^N)^T               & -2\delta+\theta_k
                                      \end{bmatrix}
        \begin{bmatrix}
            v_k \\ s_k
        \end{bmatrix} = 0,                                                      \\
        \label{optimality condition1.3} & \|[v_k; s_k]\| = 1.
    \end{align}
\end{subequations}
    Moreover, $-\theta_k$ is the smallest eigenvalue of the perturbed homogenized matrix $F_k$, i.e., $-\theta_k = \lambda_{\mathrm{min}}(F_k)$.
\end{lemma}
\begin{proof}
    By the optimality condition of the standard trust-region subproblem, $[v_k; s_k]$ is the optimal solution if and only if there exists a dual variable $\theta_k \geq 0$ such that
    \begin{equation*}
        \begin{bmatrix}
            M_k^N + \theta_k  I & \bar{g}_k^N          \\
             (\bar{g}_k^N)^T                  & -2\delta+\theta_k
        \end{bmatrix} \succeq 0, \ \begin{bmatrix}
            M_k^N + \theta_k  I & \bar{g}_k^N             \\
             (\bar{g}_k^N)^T                & -2\delta+\theta_k
        \end{bmatrix} \begin{bmatrix}
            v_k \\ s_k
        \end{bmatrix} = 0, \ \text{and} \  \theta_k  (\|[v_k; s_k]\| - 1) = 0.
    \end{equation*}
    With Lemma \ref{relationship}, we have $\lambda_{\text{min}}(F_k) < -2\delta \leq 0$.
    Therefore, $\theta_k \geq  - \lambda_{\text{min}}(F_k)>  2\delta \geq 0$, and further $ \|[v_k; s_k]\| = 1 $. Moreover, by \eqref{optimality condition1.2}, we obtain
    \begin{equation*}
        \begin{bmatrix}
            M_k^N   & \bar{g}_k^N   \\
             (\bar{g}_k^N)^T  & -2\delta
        \end{bmatrix} \begin{bmatrix}
            v_k \\ s_k
        \end{bmatrix} = -\theta_k \begin{bmatrix}
            v_k \\ s_k
        \end{bmatrix}.
    \end{equation*}
    Multiplying the equation above by $ \left[ v_k ; s_k \right]^T $, we have
    \begin{equation*}
        \min_{\|[v; s]\| \le 1} \psi_k(v, s; \delta) = -\theta_k.
    \end{equation*}
    Note that with \eqref{optimality condition1.3}, the optimal value of problem \eqref{hsodm.subproblem} is equivalent to the smallest eigenvalue of $F_k$, that is, $\lambda_{\text{min}}(F_k)$. Thus, $-\theta_k = \lambda_{\text{min}}(F_k)$. This complete the proof.
\end{proof}

Based on the above optimality condition, we present the following corollary, which follows directly from Lemma \ref{optimality condition1}, and thus we omit its proof here.
\begin{corollary}
    \label{optimality condition2}
    The equation \eqref{optimality condition1.2} in Lemma \ref{optimality condition1} can be rewritten as
    \begin{equation}\label{optimality condition2.1}
        \left(M_k^N + \theta_k I\right)  v_k =  - s_k \bar{g}_k^N \quad \text{and} \quad  (\bar{g}_k^N)^T v_k  =  s_k (2\delta - \theta_k).
    \end{equation}
    Furthermore,
    \begin{enumerate}
        \item[(1)] If $s_k = 0$, then we have
            \begin{equation}\label{optimality condition2.2}
                \left(M_k^N + \theta_k I\right)  v_k = 0 \quad \text{and} \quad  (\bar{g}_k^N)^T v_k  = 0,
            \end{equation}
            where the first equality implies that $(-\theta_k, v_k)$ is the eigenpair of the matrix $M_k^N$.
        \item[(2)] If $s_k \neq 0$, then we have
            \begin{equation}
                \label{optimality condition2.3}
                (\bar{g}_k^N)^T p_k = 2\delta -\theta_k \quad \text{and} \quad \left(M_k^N+\theta_k  I\right) p_k =-g_k^N,
            \end{equation}
            where $p_k =v_k / s_k$.
    \end{enumerate}
\end{corollary}

The following corollary guarantees the existence of a nontrivial direction $v_k$ provided that $\bar{g}_k^N \neq 0$, which is a necessary condition for generating a nonzero tangential step.
\begin{corollary}[Nontriviality of direction $v_k$]\label{Nontriviality}
    If $\bar{g}_k^N \neq 0$, then $v_k \neq 0$.
\end{corollary}
\begin{proof}
    We prove this by contradiction. Suppose that $v_k = 0$. Then, we have $s_k \bar{g}_k^N = 0$ with equation \eqref{optimality condition2.1} in Lemma \ref{optimality condition2}. It further implies that $s_k = 0$ due to $\bar{g}_k^N \neq 0$. However, $[ v_k ; s_k]=0$ contradicts to the equation $\|[v_k; s_k]\| = 1$ in the optimality condition. Therefore, we have $v_k \neq 0$.
\end{proof}

\begin{corollary}\label{sksign}
    For the sign function value $\text{sign}(-(\bar{g}_k^N)^T v_k)$, we always have $\text{sign}(-(\bar{g}_k^N)^T v_k) s_k = |s_k|$.
\end{corollary}
\begin{proof}
    By the second equation of optimal condition \eqref{optimality condition2.1} and the fact that $\delta < \theta_k$, we obtain that
    $$
        \text{sign}(-(\bar{g}_k^N)^T v_k) = \text{sign}(s_k),
    $$
    and it implies
    $$
        \text{sign}(-(\bar{g}_k^N)^T v_k)s_k = \text{sign}(s_k) s_k = |s_k|.
    $$
    This completes the proof.
\end{proof}

\begin{corollary}\label{gkN0}
Suppose that $\bar{g}_k^N=0$, then the following statements hold:
\begin{itemize}
\item[(1)] $\text{ If } \lambda_{\mathrm{min}}(M_k^N) > -2\delta, \text{ then } s_k = 1$. 
\item[(2)] $\text{ If } \lambda_{\mathrm{min}}(M_k^N) < -2\delta, \text{ then } s_k = 0$. 
\end{itemize}
\begin{proof}
When $g_k^N=0$, the subproblem \eqref{hsodm.subproblem} transform 
\begin{equation*}
 \min_{\|[v; s]\| \le 1} \psi_k(v, s; \delta)= v^TM_k^Nv-2s^2 \delta.
\end{equation*}
By contradiction, we first show that statement 1 holds. Suppose that $s_k\neq 1$, then \eqref{optimality condition1.3} yields $v_k \neq 0$. Thus, 
\begin{equation}\label{cotrc}
\psi_k(v_k, s_k; \delta)= v_k^TM_k^Nv_k-2s_k^2 \delta \geq -2(\|v_k\|^2+s_k^2)  \delta \geq -2\delta =\psi_k(0, 1; \delta).
\end{equation}
It is clear that equation \eqref{cotrc} contradicts the optimality condition. Thus, we obtain that $s_k=1$.
The second statement follows by a similar argument, and we omit the proof.
\end{proof} 
\end{corollary}
Corollary \ref{gkN0} plays a central role: given that the first-order conditions of the tangential subproblem hold, it employs second-order curvature information to distinguish local minima from saddle points and guide the algorithm to terminate or continue descending. It provides the essential theoretical guarantee for ensuring the algorithm to find an approximate second-order stationary point of the barrier problem \eqref{barr}.

The following lemma shows that whenever the algorithm is in the large-value case (i.e., $\|p_k\|\geq \Delta$), the tangential predicted reduction is bounded below, which is essential for establishing the sufficient descent property.
\begin{lemma}\label{tpredbound}
For all $k\geq 0$, if $\|p_k\| \geq \Delta$, then
\begin{equation}\label{tpredbound1}
\text{tpred}_k(t_k) \geq \frac{1}{2}\delta \|p_k\|^2 \geq 0.
\end{equation}
\end{lemma}
\begin{proof}
From the definition of ${\hat{t}}_k$, $\bar{g}_k$, $M_k$ and \eqref{tpred}, we obtain
\begin{align*}
& (\bar{g}_k^N)^T p_k+\frac{1}{2}p_k^T M_k^N p_k \nonumber\\
&=\bar{g}_k^T{\hat{t}}_k+\frac{1}{2}{{\hat{t}}_k}^T M_k {\hat{t}}_k \nonumber\\
&=
\begin{pmatrix}
    g_k + B_k n_x \nonumber\\
    -\mu ( e - Y_k^{-1} n_y )  
\end{pmatrix}^T
\begin{pmatrix}
t_x\\
Y_k^{-1}t_y
\end{pmatrix}
+\frac{1}{2}
\begin{pmatrix}
t_x\\
Y_k^{-1}t_y
\end{pmatrix}^T 
\begin{pmatrix}
    B_k & 0 \\
    0 & \mu I 
\end{pmatrix}
\begin{pmatrix}
t_x\\
Y_k^{-1}t_y
\end{pmatrix}  \nonumber\\
&= \left( g_k + B_k n_x\right)^T t_x  +\frac{1}{2}\left( t_x^T B_k t_x- t_y^T Y^{-2}_k t_y\right)
-\mu \left(e^T Y^{-1}_k t_y - n_y^T Y_k^{-2} t_y \right) \nonumber\\
&= -\text{tpred}_k(t_k).
\end{align*}

If $s_k \neq 0$ and $|s_k| <\nu$, with the optimality condition \eqref{optimality condition2.1} in Lemma \ref{optimality condition1} and Corollary \ref{sksign}, we have
\begin{equation*}
       p_k^T M_k^N p_k = - \theta_k \|p_k\|^2 - s_k^2 (2\delta - \theta_k) \quad \text{and} \quad
        (\bar{g}_k^N)^T p_k = |s_k| (2\delta -\theta_k).
    \end{equation*}
Employing the above result, it is clear that
\begin{align}\label{tpredbound.1}
\text{tpred}_k(t_k) &=-|s_k| (2\delta - \theta_k)+ \frac{1}{2}\theta_k \|p_k\|^2+ \frac{1}{2}s_k^2  (2\delta - \theta_k) \nonumber\\
&= \frac{1}{2}\left(s_k^2-|s_k|\right) (2\delta - \theta_k)+\frac{1}{2}\theta_k \|p_k\|^2 \nonumber\\
&\geq \frac{1}{2}\delta \|p_k\|^2,
\end{align}
where the last inequality follows from $|s_k|\leq 1$, $\alpha_k \in (0, 1)$ and $\theta_k >2\delta >\delta$.

If $s_k \neq 0$ and $|s_k| \geq \nu$, with equation \eqref{optimality condition2.3} in Lemma \ref{optimality condition1}, we derive that
\begin{equation*}
       p_k^T M_k^N p_k = - \theta_k \|p_k\|^2 -  (\bar{g}_k^N)^T p_k \quad \text{and} \quad
         (\bar{g}_k^N)^T p_k = 2\delta - \theta_k.
    \end{equation*}
which future implies that
\begin{align}\label{tpredbound.2}
\text{tpred}_k(t_k) &= \frac{1}{2}\theta_k \|p_k\|^2 + \frac{1}{2}(\bar{g}_k^N)^T p_k-(2\delta - \theta_k) \nonumber\\
&=\frac{1}{2}\theta_k \|p_k\|^2+\frac{1}{2}(\theta_k-2\delta) \nonumber\\
&\geq \frac{1}{2}\delta \|p_k\|^2.
\end{align}
Combining \eqref{tpredbound.1} and \eqref{tpredbound.2}, the proof is thus completed.
\end{proof}

For ease of explanation, we first define the multiple of the merit function $ \phi $ as 
\begin{equation}
  \tilde{\phi}( x , y ; \pi) := \cfrac{1}{\pi} \phi( x , y ; \pi )= \cfrac{1}{\pi} \left( f(x)- \mu \sum^m_{i=1}\ln y^{(i)} \right) + \|h(x)+y\| \quad (y>0) . \nonumber
\end{equation}
Since $ \phi $ is reduced sufficiently at every new iterate in the SODIPA, 
we have that
\begin{equation*}
 \tilde{\phi}( x_k , y_k ; \pi_{k-1} ) \leq \tilde{\phi}( x_{k-1} , y_{k-1} ; \pi_{k-1} ) -\frac{\eta\alpha_k \text{pred}_k (d_k)}{\pi_k}. 
\end{equation*}
Therefore,
\begin{align}\label{tildephi}
    \tilde{\phi}( x_k , y_k ; \pi_k ) \leq &~ \tilde{\phi}( x_{k-1} , y_{k-1} ; \pi_{k-1} ) \nonumber\\
    &~ +\left( \frac{1}{\pi_k} - \frac{1}{\pi_{k-1}} \right) \left( f_k - \mu \sum^m_{i=1}\ln y_k^{(i)} \right) -\frac{\eta\alpha_k \text{pred}_k (d_k)}{\pi_k}.
\end{align}
Note that $\text{pred}_k (d_k)>0$, since $\pi_k$ is set to satisfy \eqref{penapara}.

\begin{lemma}\label{ykbound}
  Assume that assumption (A2) holds. Then the sequence $ \{y_k\} $ is bounded, which implies that $ \{\phi( x_k , y_k ; \pi_k )\} $ is bounded below.
\end{lemma}
\begin{proof}
  Assumption (A2) implies that $ \{f_k \} $ is bounded below and $ \{h_k \} $ is bounded. Suppose that $\gamma_1$ represents the upper bound of $ \{-f_k\} $ and $\| h_k \|$. We have logarithmic inequalities that
  \begin{equation}\label{lny}
    \sum_{i=1}^m \ln y_k^{(i)} \leq m \ln \|y_k\|_{\infty} \leq m \ln \|y_k\|.
  \end{equation}
   From \eqref{lny}, the fact that the sequence $\{ \pi_k \}$ is monotonic non-decreasing, expanding the right side of the inequality in (\ref{tildephi}) and summing up, it can be inferred that
  \begin{equation}\label{uptildephi}
    \tilde{\phi}( x_k , y_k ; \pi_k ) \leq \tilde{\phi}( x_0 , y_0 ; \pi_0 ) +\left( \frac{1}{\pi_0} - \frac{1}{\pi_k} \right) ( \gamma_1 + \mu m \max_{0 \leq i \leq k} \ln \| y_i \| ). \nonumber
  \end{equation}
  Conversely, using the definition of $ \tilde{\phi} $, we can also obtain
    \begin{equation}\label{downtildephi}
    \tilde{\phi}( x_k , y_k ; \pi_k ) \geq - \frac{1}{\pi_k} ( \gamma_1 + \mu m \ln \| y_k \| ) + \| y_k \| - \| h_k \| \nonumber
  \end{equation}
  for any $k$. Now, we define the indices $l_i$ such that the condition $ \| y_{l_i} \| = \max_{k \leq l_i} \| y_k \| $ is satisfied. Then combining the above two inequalities for $k$ given by any such $ l_i $ we have that
  \begin{equation}
    - \frac{1}{\pi_{l_i}} ( \gamma_1 + \mu m \ln \| y_{l_i} \| )  + \| y_{l_i} \| - \| h_{l_i} \| 
    \leq  \tilde{\phi}( x_0 , y_0 ; \pi_0 ) +\left( \frac{1}{\pi_0} - \frac{1}{\pi_{l_i}} \right) ( \gamma_1 + \mu m \ln \| y_{l_i} \| ) \nonumber 
  \end{equation}
  and thus
  \begin{equation}\label{upyli}
    \| y_{l_i} \| \leq \tilde{\phi}( x_0 , y_0 ; \pi_0 ) + \frac{1}{\pi_0} ( \gamma_1 + \mu m \ln \| y_{l_i} \| ) +\gamma_1 . \nonumber
  \end{equation}
  Since the ratio $ (\ln \| y \| / \| y \|) $ tends to $0$ when $ \| y \| \rightarrow \infty $, 
  $ \{ y_{l_i} \} $ must be bounded. By definition of the indices $ l_i $, we conclude that the whole sequence $ \{ y_k \} $ is bounded. It follows further that $ \{\phi( x_k , y_k ; \pi_k )\} $ is bounded below.
\end{proof}

Note that $ \{ y_k \} $ is bounded above and $\{f_k\}$ is bounded below. Hence, it is evident that adding a constant to the objective function $f$ makes
\begin{equation}
  f_k- \mu \sum^m_{i=1}\ln y_k^{(i)} \geq 0 
\nonumber
\end{equation}
at all iterations. 
Then, using \eqref{tildephi} and the fact that $ \pi_k $ is nondecreasing imply that
\begin{equation}\label{tildephi2}
 \tilde{\phi}( x_k , y_k ; \pi_k ) \leq \tilde{\phi}( x_{k-1} , y_{k-1} ; \pi_{k-1} )-\frac{\eta\alpha_k \text{pred}_k (d_k)}{\pi_k}
\end{equation}
for all $k$. Together with $\text{pred}_k (d_k)>0$, it follows that $\{\tilde{\phi}( x_k , y_k ; \pi_k )\} $ is nondecreasing.

In the following lemma, we provide a stronger bound on the normal predicted reduction $\text{npred}_k (n_k)$ of a solution, satisfying the normal Cauchy decrease condition.

\begin{lemma}\label{npredlow}
Assume that assumption (A2) holds, and $ y_k > 0$. Let $ n_k =
   \begin{pmatrix}
  n_x \\
  n_y
\end{pmatrix}$ be a solution to problem \eqref{norm3} satisfying the normal Cauchy decrease condition \eqref{npred}. Then
\begin{equation}\label{npredboun}
\gamma_c \mathrm{npred}_k (n_k) \geq \|h_k+y_k\|\mathrm{npred}_k (n_k) \geq \frac{1}{6}\gamma_n \frac{\left\| 
    \begin{pmatrix}
      A_k \\
      Y_k 
    \end{pmatrix}
    (h_k+y_k)
    \right\|^2}
    {\left\| 
    \begin{pmatrix}
      A_k^T & Y_k 
    \end{pmatrix}
    \right\|^2 }
\end{equation}
  where $ \gamma_n $ is used in \eqref{NCauchycon} and $\gamma_c$ is a positive constant.
\end{lemma}
\begin{proof}
We first consider the inequality on the right-hand side of \eqref{npredboun}.
Substituting $n$ with $u$ in \eqref{NCauchypoi} yields that $ \beta_k^c $ is a solution of
  \begin{equation}\label{NCu}
   \underset{\beta \geq 0}{\text{minimize}} \quad  \frac{1}{2} \| h_k+ y_k + \beta (A_k^T u_x^c + Y_k u_y^c)\|^2 \\
\end{equation}
with $u_k^c := \begin{pmatrix}
                 u_x^c \\
                 u_y^c 
               \end{pmatrix}$.
For $\beta_k^c \geq 0$, using the definition of $u_k^c$ in \eqref{ukc}, the normal Cauchy decrease condition \eqref{NCauchycon}, the Cauchy-Schwarz inequality and the fact that $ a^2 -b^2 \leq 2 a (a-b) $, it can be inferred that
  \begin{align}\label{negnpred}
    &  - \| h_k + y_k \| \text{npred}_k(n_k) \nonumber \\
    & \overset{\rm{\eqref{NCauchycon}}} \leq -\gamma_n \| h_k + y_k \| \text{npred}_k(\beta_k^c n_k^c) \nonumber  \\
    &  =  -\gamma_n \| h_k + y_k \| \left[\left\| h_k+y_k \right\| - \left\| h_k+y_k + \beta_k^c \left(A_k^T n_x^c +n_y^c\right) \right\| \right] \nonumber  \\
    &\leq-\frac{\gamma_n}{2} \left(\left\| h_k+y_k \right\|^2- \left\| h_k+y_k +\beta_k^c \left(A_k^T u_x^c + Y_k u_y^c \right) \right\|^2 \right) \nonumber  \\
    &  = -\frac{\gamma_n}{2}\left( -(\beta_k^c)^2 \left\| A_k^T u_x^c + Y_k u_y^c \right\|^2 -2 \beta_k^c (h_k+y_k)^T \left(A_k^T u_x^c + Y_k u_y^c\right) \right) \nonumber  \\ 
   &\overset{\rm{\eqref{ukc}}} = \gamma_n \left( -\beta_k^c \left\| u_k^c \right\|^2 + \frac{1}{2} (\beta_k^c)^2 \left\| 
    \begin{pmatrix}
      A_k^T & Y_k 
    \end{pmatrix}
     u_k^c \right\|^2 \right) \nonumber  \\
    &\leq \gamma_n \beta_k^c \left\| u_k^c \right\|^2 \left( -1 + \frac{1}{2} \beta_k^c \left\|
    \begin{pmatrix}
      A_k^T & Y_k 
    \end{pmatrix}
    \right\|^2 \right).
    \end{align}
Hence, we can derive from \eqref{negnpred} that $ \text{npred}_k (n_k) \geq 0 $ provided
\begin{equation} 
-1 + \frac{1}{2} \beta_k^c \left\| 
 \begin{pmatrix}
  A_k^T & Y_k 
 \end{pmatrix}
 \right\|^2  \leq 0. \nonumber
 \end{equation}
since $\beta_k^c \geq 0$. The above inequality is equivalent to $\beta_k^c \in  \left[ 0, \bar{\beta}_k \right]$, where
 \begin{equation}\label{barbetak}
   \bar{\beta}_k := \frac{2}{
   \|    
   \begin{pmatrix}
      A_k^T & Y_k 
    \end{pmatrix}
   \|^2}.
 \end{equation}
 Let
 \begin{equation}\label{omegak}
   \omega_k := \frac{1}{3
   \|    
   \begin{pmatrix}
      A_k^T & Y_k 
    \end{pmatrix}
   \|^2}.
 \end{equation}
It follows from \eqref{negnpred}, \eqref{barbetak} and \eqref{omegak} that $ 0 < \omega_k \leq \bar{\beta}_k $. Thus, we have
\begin{align}\label{negnpred2}
    - \| g_k + y_k \| \operatorname{npred}_k(\alpha_kn_k)
    & \leq \gamma_n \omega_k \| u_k^c \|^2 \left( -1 + \frac{1}{2} \omega_k \left\| 
    \begin{pmatrix}
      A_k^T & Y_k 
    \end{pmatrix}
    \right\|^2 \right) \nonumber\\
    & \leq  -\frac{1}{6}\gamma_n\| u_k^c \|^2 \frac{1} 
    {\left\| 
    \begin{pmatrix}
      A_k^T & Y_k 
    \end{pmatrix}
    \right\|^2} \nonumber\\
    &\overset{\rm{\eqref{ukc}}} = -\frac{1}{6}\gamma_n \frac{\left\| 
    \begin{pmatrix}
      A_k \\
      Y_k 
    \end{pmatrix}
    (h_k+y_k)
    \right\|^2} 
    {\left\| 
    \begin{pmatrix}
      A_k^T & Y_k 
    \end{pmatrix}
    \right\|^2},
\end{align}
where the second inequality follows from that $\omega_k \left\| 
\begin{pmatrix}
  A_k^T & Y_k 
\end{pmatrix}
\right\|^2 \leq 1$. Thus, it is clear that \eqref{negnpred2} implies the desired result.
The left-hand side of \eqref{npredboun} holds trivially because the sequences $\{h_k\}$ and $\{y_k\}$ are bounded.
The proof is then complete.
\end{proof}

\begin{lemma}
Suppose that assumptions (A2), (A4) and (A5) hold. Then, there exists a positive constant $\gamma_2>0$ such that 
  \begin{equation}\label{upred}
    \left\|
    \begin{pmatrix}
      n_x \\
      Y_k^{-1} n_y
      \end{pmatrix}
\right\| \leq \gamma_2 \mathrm{npred}_k (n_k).
\end{equation}
\end{lemma}
\begin{proof}
If $y_k+h_k=0$, \eqref{npred} and \eqref{npred0} implies that $A_k^Tn_x+n_y=0$. In addition, $n_k$ is required to satisfy the range space condition \eqref{ranspacon}. So, we get that 
\begin{equation*}
A_k^T(A_k \omega_k)+Y_k^2\omega_k=\left(A_k^TA_k+Y_k^2\right)\omega_k=0.
\end{equation*}
Since $A_k^TA_k+Y_k^2$ is positive definite, we have $\omega_k=0$, which further yields $n_k=0$ from \eqref{npred}. Consequently, $\mathrm{npred}_k (n_k)=0$, and thus \eqref{upred} is trivially satisfied.

We now prove the case of $y_k+h_k\neq0$ below.
It follows from Lemma \ref{npredlow} that 
\begin{equation*}
\|h_k+y_k\|\mathrm{npred}_k (n_k) \geq \frac{1}{6}\gamma_n \frac{\left\| 
    \begin{pmatrix}
      A_k \\
      Y_k 
    \end{pmatrix}
    (h_k+y_k)
    \right\|^2}
    {\left\| 
    \begin{pmatrix}
      A_k^T & Y_k 
    \end{pmatrix}
    \right\|^2 } 
 \overset{\rm{\eqref{minsv}}} \geq \frac{1}{6}\gamma_n \frac{\hat{\sigma}^2 \|h_k+y_k\|^2}
    {\left\| 
    \begin{pmatrix}
      A_k^T & Y_k 
    \end{pmatrix}
    \right\|^2 }.
\end{equation*}
Further derivation gives
\begin{equation*}
\mathrm{npred}_k (n_k) \geq \frac{1}{6}\gamma_n \frac{\hat{\sigma}^2 \|h_k+y_k\|}
    {\gamma_{\text{sup}}^2} \overset{\rm{\eqref{ukbound}}} \geq \frac{1}{6} \gamma_n \frac{{\hat{\sigma}}^2 \|u_k\|}
    {\gamma_{\text{sup}}^2 \kappa_u},
\end{equation*}
where 
$\gamma_{\text{sup}}:=  \sup_k \|
\begin{pmatrix}   
A_k^T & Y_k
\end{pmatrix} \|$
follows from that the sequences $ \{A_k\} $ and  $ \{y_k\} $ are bounded. Naturally, we obtain the following desired result
\begin{equation*}
\left\|  
\begin{pmatrix}
      n_x \\
      Y_k^{-1} n_y
\end{pmatrix}\right\|
\overset{\rm{\eqref{uknk}}}=\|u_k\|
\leq \gamma_2 \mathrm{npred}_k (n_k).
\end{equation*}
The proof is then complete.
\end{proof}

\begin{lemma}\label{sigmakbound}
Suppose that assumptions (A1)-(A5) are hold. Then the sequence of penalty parameters $ \{ \pi_k \} $ is bounded. In addition, there exists an index $ k_1 $ and positive scalars $ \bar{\pi} $ and $\gamma_3$ such that for all $ k \geq k_1 $, $\pi_k= \bar{\pi}$
  and 
\begin{equation}\label{predgapttpred}
    \mathrm{pred}_k (d_k) \geq \gamma_3 \mathrm{tpred}_k (t_k),
\end{equation}
holds.
\end{lemma}
\begin{proof}
In Algorithm \ref{Alg1}, $\pi_k$ is chosen to be sufficiently large so that
\begin{equation}\label{repred2'}
\mathrm{pred}_k (d_k) \geq \rho \pi_k \mathrm{npred}_k (n_k),
\end{equation}
where, as in \eqref{repred2} and \eqref{chi}.
By Assumption (A2) and Lemma \ref{ykbound}, we have that $\mathrm{npred}_k (n_k) \leq \|h_k+y_k\|$ is bounded. Therefore, using Assumption (A2), \eqref{upred} and \eqref{chi}, there is a positive constant ${\gamma}_3^{\prime}$ such that 
\begin{align*}\label{chibound}
\chi_k -
&= - g_k^T n_x - \frac{1}{2}n_x^T B_k n_x + \mu \left( e^T Y_k^{-1} n_y -\frac{1}{2} n_y^T Y_k^{-2} n_y  \right) \nonumber\\
& \geq  - \left\|g_k^T n_x\right\| - \left\| \mu  e^T Y_k^{-1} n_y\right\|- \frac{1}{2}\left\|n_x^T B_k n_x\right\| -\frac{1}{2}\left\|\mu n_y^T Y_k^{-2} n_y\right\| \nonumber\\
& \geq  -\| g_k\| \| n_x\| - \frac{1}{2} \| B_k\| \| n_x\|^2 -\mu \|e\| \| Y_k^{-1} n_y\| -\frac{1}{2}\mu \| Y_k^{-1} n_y\|^2 \nonumber\\
& \overset{\rm{\eqref{upred}}}\geq -{\gamma}_3^{\prime} \mathrm{npred}_k (n_k).
\end{align*}
So, 
\begin{equation}\label{repred3}
\mathrm{pred}_k (d_k) \geq \pi_k \mathrm{npred}_k (n_k) + \mathrm{tpred}_k (t_k) -{\gamma}_3^{\prime} \mathrm{npred}_k (n_k).
\end{equation}
Since the non-negativity of $\mathrm{npred}_k (n_k)$ and  $\mathrm{tpred}_k (t_k)$, we deduce from this inequality that \eqref{repred2'} is satisfied if $\pi_k \geq {\gamma}_3^{\prime}/(1-\rho)$. Therefore, we know that $\pi_k$ will never increase, provided that  $\pi_k \geq {\gamma}_3^{\prime}/(1-\rho)$. This conclusion indicates that after some iterations, as in $k_1$, $\pi_k$ remains unchanged at a certain constant $\bar{\pi}$.

Now, \eqref{repred2'} and \eqref{repred3} suggest
\begin{align*}\label{dktk}
\mathrm{pred}_k (d_k) \overset{\rm{\eqref{repred3}}} \geq \mathrm{tpred}_k (t_k) -{\gamma}_3^{\prime} \mathrm{npred}_k (n_k)
\overset{\rm{\eqref{repred2'}}} \geq \mathrm{tpred}_k (t_k) -\frac{{\gamma}_3^{\prime}}{\rho \pi_k} \mathrm{pred}_k(d_k),
\end{align*}
so that \eqref{predgapttpred} holds with $1/\gamma_3= 1+{\gamma}_3^{\prime}/\rho \pi_{\text{min}}$.
\end{proof}

\begin{lemma}\label{yawfr0}
Suppose that assumptions (A1)-(A5) hold. Then $ \{ y_k \} $ is uniformly bounded away from zero.
\end{lemma}
\begin{proof}
Based on Lemma \ref{sigmakbound}, we obtain $ \pi_k= \overline{\pi} $ for all $ k \geq k_1 $. From Algorithm \ref{Alg1} we have that
\begin{equation}
 \phi ( x_k , y_k ; \bar{\pi} ) \leq \phi ( x_{k_1} , y_{k_1} ; \bar{\pi}) , \; \text{for} \; k \geq k_1. \nonumber
\end{equation}
Thus
\begin{equation*}
  - \mu \sum^m_{i=1}\ln y_k^{(i)} \leq \phi ( x_{k_1} , y_{k_1} ; \bar{\pi} ) - f_k - \bar{\pi} \| h_k + y_k \| \leq \phi ( x_{k_1} , y_{k_1} ; \bar{\pi} ) - f_k. 
\end{equation*}
Since $ \{f_k\} $ is bounded below and $\{y_k\}$ is bounded by Lemma \ref{ykbound}, we conclude that $\{y_k\}$ is uniformly bounded away from zero, that is, there exists a positive constant $y_{\text{min}}$ independent of the iteration index $k$, such that $y_k^{(i)} \geq y_{\text{min}}>0$ holds for all $k>0$.
\end{proof}

We next establish an upper bound on $d_k$ for the large-value case.
\begin{lemma}
Suppose that assumptions (A2)-(A4) hold. In the large-value case, i.e., $\|p_k\| \geq \Delta$, there exists a constant $\gamma_4>0$ such that 
\begin{equation}\label{dktk}
\|d_k\|\leq ( 1+\gamma_5 )\|t_k\| \leq \frac{ \gamma_N}{\nu}( 1+\gamma_5 ).
\end{equation}
\end{lemma}
\begin{proof}
We can deduce from \eqref{defhatt} and \eqref{tN} that
\begin{equation*}\label{tkNkpk}
t_k=D_k^{-1}{\hat{t}}_k=N_kp_k.
\end{equation*}
So, together with \eqref{Nkbou}, we have 
\begin{equation}\label{tknk}
\|t_k\|=\|N_kp_k\| \overset{\rm{\eqref{Nkbou}}} \geq  \sigma_{\min} (N_k)\|p_k\| \geq \frac{\Delta}{\gamma_N\|n_k\|}\|n_k\|.
\end{equation}
Moreover, \eqref{uknk} and \eqref{ukbound} follow that
\begin{equation}\label{nkck}
\|n_k\| \overset{\rm{\eqref{uknk}}}= \|D_k^{-1}u_k\| \overset{\rm{\eqref{ukbound}}} \leq \kappa_u \gamma_D\|h_k+y_k\|.
\end{equation}
Since the sequences $\{y_k\}$ and $\{h_k\}$ are bounded, we deduce from  \eqref{tknk} and \eqref{nkck} that there exists a constant $\gamma_4>0$ such that
\begin{equation}\label{nktk}
\|n_k\| \leq \gamma_4 \|t_k\|.
\end{equation}
By employing \eqref{dcomposite} and the result from \eqref{nktk}, it can be derived that 
\begin{equation}\label{dktk1}
\|d_k\|=\|n_k+t_k\| \leq \|n_k\|+\|t_k\| \overset{\rm{\eqref{nktk}}} \leq ( 1+\gamma_4 )\|t_k\|.
\end{equation}
Additionally, we consider the bound of $t_k$ in the case of large values.

Case (1). When $|s_k| < \nu$, we can obtain that
\begin{equation*}
\|t_k\| \leq \gamma_N\|p_k\| =\gamma_N\|v_k\| \leq \gamma_N.
\end{equation*}

Case (2). When $|s_k| \geq \nu$, we can obtain that
\begin{equation*}
\|t_k\| \leq \gamma_N\|p_k\| =\gamma_N\frac{\|v_k\|}{|s_k|} \leq \gamma_N\frac{\sqrt{1-|s_k|^2}}{|s_k|} \leq \frac{ \gamma_N}{\nu}.
\end{equation*}
Since $\nu < 1$, the two cases imply that 
\begin{equation}\label{tkbound}
\|t_k\| \leq \frac{ \gamma_N}{\nu}.
\end{equation}
Combine \eqref{dktk1} and \eqref{tkbound}, the proof is then complete.
\end{proof}

\begin{lemma}\label{ddbound}
The directional derivative of the penalty function satisfies 
\begin{equation}
 D \phi_k (x_k,y_k;d_k) \leq - \text{pred}_k (d_k)-\frac{1}{2}d_x^TB_kd_x.
\end{equation}
\end{lemma}
\begin{proof}
It follows directly from \cite{Waltz2006} that the directional derivative of $\phi $ is given by  
\begin{align*}
& D \phi_k (x_k,y_k;d_k)\nonumber\\
&={\nabla{\varphi}}(z_k)^Td_k-\pi_k\|h_k+y_k\| \nonumber\\
&\leq {\nabla{\varphi}}(z_k)^Td_k- \pi_k\left(\|h_k+y_k\|-\|h_k+y_k+A_k^Td_x+d_y\|\right)\nonumber\\
&= - \text{pred}_k (d_k)-\frac{1}{2}d_x^TB_kd_x-\frac{1}{2}\mu d_y^T Y_k^{-2}d_y\nonumber\\
&\leq -\text{pred}_k (d_k)-\frac{1}{2}d_x^TB_kd_x.
\end{align*}
The final inequality holds due to the positive definiteness of $Y_k^{-2}$.
\end{proof}

Based on the line-search strategy, we obtain the descent lemma and bound the total iterations required by line search. We then present the following lemma to characterize the sufficient decrease property.
\begin{lemma}\label{ared}
Suppose that assumptions (A1)-(A5) hold. When $\|p_k\| \geq \Delta$ and $\nu \in(0,1/2)$
the backtracking line search terminates with $\alpha_k=\gamma^{j_k}\alpha_{k,0}$, and $j_k$ is upper bounded by 
\begin{equation*}
j_N:= \left \lceil \log_\gamma\left( \frac{\xi^{\prime}\nu\Delta}{\gamma_N^2(1+\gamma_5)} \right) \right\rceil,
\end{equation*}
and the merit function value associated with the stepsize $\alpha_k$ satisfies
\begin{align*}
&\phi(x_{k+1},y_{k+1};\pi_k)-\phi(x_k,y_k;\pi_k) \nonumber\\
&\leq -\frac{\eta}{2}\gamma_3\min \left\{ \gamma\xi^{\prime}\delta \Delta , \frac{3}{4}\delta, \frac{1}{\gamma_N\gamma_D^{\prime}\gamma_g } \delta^3, \frac{\tau y_{\text{min}}  }{(1+\gamma_4)\gamma_N}\delta \Delta \right\}.
\end{align*}
\end{lemma}
\begin{proof}
First, we analyze the case where the backtracking line search terminates after the first iteration.
By virtue of the definition of $\alpha_k^{\text{max}}$ in \eqref{akmax} and \eqref{dktk}, it follows that
\begin{equation*}
\alpha_k^{\text{max}}=\min\left\{1, \min_i \left(\frac{\tau y_k^{(i)}}{|dy^{(i)}|}\right) \right\}.
\end{equation*}
Then, when $\alpha_k^{\text{max}}=\min_i \left(\frac{\tau y_k^{(i)}}{|dy^{(i)}|}\right)$, using the properties of $\{y_k\}$ established in Lemma \ref{yawfr0}, we can obtain that 
\begin{equation*}
\alpha_k^{\text{max}}=\min_i \left(\frac{\tau y_k^{(i)}}{|dy^{(i)}|}\right) 
\geq   \frac{\tau y_{\text{min}}}{\|dy\|}
\geq \frac{\tau y_{\text{min}}}{\|d_k\|}
\geq  \frac{\tau y_{\text{min}}}{(1+\gamma_4)\gamma_N\|p_k\|}.
\end{equation*}
Thus, we can derive the decrease in the merit function as follows
\begin{align}
\phi(x_{k+1},y_{k+1};\pi_k)-\phi(x_k,y_k;\pi_k) 
\leq -\frac{\eta}{2}  \alpha_k^{\text{max}} \gamma_3 \delta \|p_k\|^2
\leq -\frac{\tau \eta \gamma_3 y_{\text{min}}  }{2(1+\gamma_4)\gamma_N}\delta \Delta.
\end{align}
Otherwise, when $\alpha_k^{\text{max}}=1$, we consider the following two cases.

Case (1). When $|s_k| < \nu$, we can obtain that
\begin{align}
\phi(x_{k+1},y_{k+1};\pi_k)-\phi(x_k,y_k;\pi_k) 
\leq -\frac{\eta}{2}   \gamma_3 \delta \|p_k\|^2
\leq -\frac{3  \eta\gamma_3}{8}  \delta ,
\end{align}
where the last inequality is due to $\|p_k\|=\|v_k\|=\sqrt{1-s_k^2}\geq \sqrt{3}/2$.

Case (2). When $|s_k| \geq \nu$, we first establish a bound for $\|\bar{g}_k\|$.
\begin{equation}\label{nkbun}
\|n_k\|=\|D_k^{-1}u_k\|\leq \gamma_D\|h_k+y_k\|, 
\end{equation}
By the boundedness of  $\{h_k\}$ and $\{y_k\}$, inequality \eqref{nkbun} implies that $\|n_k\|$ uniformly bounded. We further know that

\begin{align*}
\|\bar{g}_k\|=\left\|  \begin{pmatrix}
    g_k + B_k n_x \\
    -\mu ( e - Y_k^{-1} n_y )  
  \end{pmatrix}\right\|
  &=\left\|  \begin{pmatrix}
    g_k\\
    -\mu e 
  \end{pmatrix}+ \begin{pmatrix}
    B_k & 0\\
    0 & \mu Y_k^{-1}  
  \end{pmatrix} \begin{pmatrix}
    n_x\\
    n_y 
  \end{pmatrix}  \right\| \nonumber\\
  &\leq \left\|  \begin{pmatrix}
    g_k\\
    -\mu e 
  \end{pmatrix}\right\| + \left\|  \begin{pmatrix}
    B_k & 0\\
    0 & \mu Y_k^{-1}  
  \end{pmatrix} \right\| \left\| \begin{pmatrix}
    n_x\\
    n_y 
  \end{pmatrix}\right\|\nonumber\\
  &\leq \|g_k\|+\mu\|e\|+\|B_k\|\|n_k\|+\mu\|Y_k^{-1}\|\|n_k\|
\end{align*}
we can easily derive that $\|\bar{g}_k\|$ is uniformly bounded, i.e., there exists a positive constant $\gamma_g$ such that $\|\bar{g}_k\|\leq \gamma_g$, by Assumption (A1) and the boundedness of $\|n_k\|$ established in \eqref{nkbun}. 
Using the definition of $\|\bar{g}_k^N\|$, Assumption (A3) yields that $\|\bar{g}_k^N\|=\|\hat{N}_k^T \bar{g}_k \|=\| N_k^T D_k^T \bar{g}_k \| \leq \gamma_N\gamma_D^{\prime}\gamma_g$, where $\|D_k\|\leq \gamma_D^{\prime}$ follows from the fact that the sequence $\{y_k\}$ is uniformly bounded away from zero in Lemma \ref{yawfr0}.
In view of equality \eqref{optimality condition2.1} in Corollary \ref{optimality condition2}, it holds for $\|\bar{g}_k^N\| \neq 0$ that
\begin{equation}
\|p_k\|=\frac{\|v_k\|}{|s_k|} \geq \frac{\theta_k-\delta}{\|\bar{g}_k^N\|} \geq \frac{\delta}{\gamma_g\gamma_N\gamma_D^{\prime}}.
\end{equation}
As for the condition $\|\bar{g}_k^N\| \neq 0$, it is automatically satisfied under $|s_k| \geq \nu$.
At this point, the decrease in the merit function is as follows
\begin{align}
\phi(x_{k+1},y_{k+1};\pi_k)-\phi(x_k,y_k;\pi_k) 
\leq -\frac{\eta}{2}   \gamma_3 \delta \|p_k\|^2
\leq -\frac{  \eta \gamma_3}{2\gamma_g\gamma_N\gamma_D^{\prime}} \delta^3.
\end{align}

We next consider the other case, where some derivations are needed to establish an upper bound on the decrement of the merit function.
 
The $Lipschitz$ continuity of $g(x)$ gives that
\begin{align*}
&f(x_k+\alpha_kd_x)-f(x_k) \nonumber\\
& \leq \alpha_k {g}_k^T d_x+\frac{L_g}{2}\alpha_k^2\|d_x\|^2,
\end{align*}
where $L_g$ is the Lipschitz
constant of $g(x)$. Using the $Lipschitz$ continuity of $h(x)$, we have that
\begin{align*}
&~ \|h(x_k+\alpha_kd_x)+y_k+\alpha_kd_y\|-\|h_k+y_k\| \nonumber\\
\leq &~ \|h_k+\alpha_kA_k^Td_x +y_k+\alpha_kd_y\|-\|h_k+y_k\|+\frac{L_h}{2}\alpha_k^2\|d_x\|^2 \nonumber\\
\leq &~ \|(1-\alpha_k)(h_k+y_k)+\alpha_k(A_k^Td_x+d_y+(h_k+y_k))\|-\|h_k+y_k\|+\frac{L_h}{2}\alpha_k^2\|d_x\|^2 \nonumber\\
\leq &~ -\alpha_k(\|h_k+y_k\|-\|h_k+y_k+A_k^Td_x+d_y\|)+\frac{L_h}{2}\alpha_k^2\|d_x\|^2,
\end{align*}
where $L_h$ is the Lipschitz constant of $h(x)$. Similarly, for any scalars $\kappa$ and $\kappa^{\prime}$ satisfying $\kappa >0$ and $\kappa^{\prime} \geq -\tau \kappa$,
\begin{align}\label{lnineq}
      \left| \ln ( \kappa + \kappa^{\prime} ) - \ln \kappa - \frac{\kappa^{\prime}}{\kappa} \right| 
      &\leq \sup_{ \kappa^{\prime\prime} \in [ \kappa, \kappa +\kappa^{\prime} ]} \left| \frac{\kappa^{\prime}}{\kappa^{\prime\prime}} -\frac{\kappa^{\prime}}{\kappa} \right| \nonumber \\
      &\leq \frac{\kappa}{\kappa + \kappa^{\prime}} \left(\frac{\kappa^{\prime}}{\kappa}\right)^2 \leq \frac{1}{ 1- \tau } \left(\frac{\kappa^{\prime}}{\kappa}\right)^2.
\end{align}
Employing \eqref{lnineq}, we obtain that
\begin{align*}
-\sum_{i=1}^m  \ln \left(y_k+\alpha_k d_y\right)^{(i)} +\sum_{i=1}^m \ln y_k^{(i)}
& \overset{\rm{\eqref{lnineq}}} \leq  \frac{\alpha_k^2}{1-\tau} \sum_{i=1}^m\left(\frac{d_y^{(i)}}{y_k^{(i)}}\right)^2 - \sum_{i=1}^m \frac{\alpha_k d_y^{(i)}}{y_k^{(i)}} \nonumber\\
& = \frac{\alpha_k^2}{1-\tau} \|Y_k^{-1}d_y\|^2-\alpha_k e^T Y_k^{-1}d_y.
\end{align*}
The above results follow that
\begin{align}\label{fabound}
&~\phi(x_k+\alpha_kd_x,y_k+\alpha_kd_y;\pi_k)-\phi(x_k,y_k;\pi_k) \nonumber\\
= &~f(x_k+\alpha_kd_x)-f(x_k)-\sum_{i=1}^m  \ln \left(y_k+\alpha_k d_y\right)^{(i)} +\sum_{i=1}^m \ln y_k^{(i)} \nonumber\\
&~ +\pi_k\left( \|h(x_k+\alpha_kd_x)+y_k+\alpha_kd_y\|-\|h_k+y_k\|\right) \nonumber\\
\leq &~ \alpha_k {g}_k^T d_x-\alpha_k \mu e^T Y_k^{-1}d_y+\frac{L_g}{2}\alpha_k^2\|d_x\|^2+\frac{L_h}{2}\alpha_k^2 \pi_k\|d_x\|^2\nonumber\\
&~ -\pi_k \alpha_k(\|h_k+y_k\|-\|h_k+y_k+A_k^Td_x+d_y\|)+\frac{\alpha_k^2\mu}{1-\tau} \|Y_k^{-1}d_y\|^2 \nonumber\\
\leq &~ \alpha_k \left( -\text{pred}_k (d_k)-\frac{1}{2}d_x^TB_kd_x-\frac{1}{2}\mu d_y^T Y_k^{-2}d_y\right )+ \frac{L_g}{2}\alpha_k^2\|d_x\|^2 \nonumber\\
&~ +\frac{L_h}{2}\alpha_k^2 \pi_k\|d_x\|^2+\frac{\alpha_k^2\mu}{1-\tau} \|Y_k^{-1}d_y\|^2\nonumber\\
\leq &~ -\alpha_k \text{pred}_k (d_k)-\frac{1}{2}\alpha_kd_x^TB_kd_x+ \frac{L_g}{2}\alpha_k^2\|d_k\|^2+\frac{L_h}{2}\alpha_k^2 \pi_k\|d_k\|^2\nonumber\\
&+\frac{\alpha_k^2\mu}{1-\tau} \|Y_k^{-1}\|^2 \|d_k\|^2 \nonumber\\
\leq &~ -\alpha_k \text{pred}_k (d_k)-\frac{1}{2}\alpha_kd_x^TB_kd_x+\alpha_k^2 \left(\frac{L_g}{2}+\frac{\mu }{(1-\tau)y_{\text{min}}^2} +\frac{L_h}{2}\pi_k\right)\|d_k\|^2 \nonumber\\
\leq &~ -\alpha_k \text{pred}_k (d_k)-\frac{1}{2}\alpha_kd_x^TB_kd_x+\gamma_5(2+\pi_k) \alpha_k^2 \|d_k\|^2,
\end{align}
where $\gamma_5:=\max\{\frac{L_h}{2}, \frac{L_g}{2}, \frac{\mu}{(1-\tau)y_{\text{min}}^2}\}$ and $y_{\text{min}}$ is defined in Lemma \ref{yawfr0}.

Now, we consider the case that the backtracking line search stop at the iteration $j \geq 0$ and the decrease condition \eqref{decrease2} is met, i.e.,
\begin{equation}\label{decrease3}
\phi(x_k+\alpha_{k,j} d_x,y_k+\alpha_{k,j} d_y;\pi_k)-\phi(x_k,y_k;\pi_k) \leq-\eta \alpha_{k,j} \text{pred}_k(d_k).
\end{equation}
Then, together with \eqref{fabound} and \eqref{decrease3}, we can deduce that
\begin{align}\label{a}
 &~\gamma_5(2+\pi_k) \alpha_k^2 \|d_k\|^2 \nonumber\\
\leq &~ (1-\eta )\alpha_k \text{pred}_k(d_k)+\frac{1}{2}\alpha_kd_x^TB_kd_x\nonumber\\
\leq &~ \alpha_k \text{pred}_k(d_k)+\frac{1}{2}\alpha_kd_x^TB_kd_x\nonumber\\
\leq &~ \alpha_k \bigg(- g_k^T d_x - \frac{1}{2}d_x^T B_k d_x+ \mu e^T Y_k^{-1} d_y -\frac{1}{2}\mu d_y^T Y_k^{-2}d_y \nonumber\\
&~ +\pi_k \left(\|h_k+ y_k \|- \| h_k+ y_k+ A_k^T d_x + d_y\| \right) \bigg)+\frac{1}{2}\alpha_kd_x^TB_kd_x\nonumber\\
\leq &~\alpha_k \bigg(\|g_k\| \|d_x\|+ \mu \|e\| \|Y_k^{-1}\| \|d_y\| +\pi_k \|
\begin{pmatrix}
A_k^T & I
\end{pmatrix}\| \|d_k\| \bigg)\nonumber\\
\leq &~\alpha_k \bigg(\|g_k\| + \mu \|e\| \|Y_k^{-1}\|  +\bar{\pi} \|
\begin{pmatrix}
A_k^T & I
\end{pmatrix}\| \bigg)  \|d_k\|\nonumber\\
\overset{\rm{\eqref{dktk}}} \leq &~ \alpha_k\left(\|g_k\| +\bar{\pi} \|
\begin{pmatrix}
A_k^T & I
\end{pmatrix}\| + \frac{m\mu}{y_{\text{min}}}  \right)\|d_k\|\nonumber\\
\leq &~ \alpha_k\xi_1\|d_k\|,
\end{align}
where the last inequality holds because the sequences $\{g_k\}$ and $\{A_k\}$ are uniformly
bounded, and $\xi_1$ is a positive constant.
Utilizing either side of inequality \eqref{a}, we can obtain
\begin{equation*}
\alpha_k \leq \frac{\xi_1}{\gamma_5(2+\pi_k)\|d_k\|}.
\end{equation*}
So, when the line search condition \eqref{decrease2} does not hold, we have
\begin{equation}\label{anohold}
\alpha_{k,j} > \frac{\xi_1}{\gamma_5(2+\pi_k)\|d_k\|}.
\end{equation}
Therefore, we are able to obtain an upper bound on the number of iterations for the line search as follows.
\begin{equation*}\label{jbound}
\gamma^j \geq \frac{\xi_1\|d_k\|}{\gamma_5(2+\pi_k) \|d_k\|^2\alpha_{k,0}} 
\geq \frac{\xi_1 \Delta}{\gamma_N\gamma_5(2+\bar{\pi})\|d_k\|^2} \overset{\rm{\eqref{dktk}}}
\geq \frac{ \xi_1 \Delta\nu^2}{\gamma_5\gamma_N^3(2+\bar{\pi})(1+\gamma_4)^2}=\frac{\xi^{\prime}\Delta \nu^2}{\gamma_N^2(1+\gamma_4)},
\end{equation*}
where $\xi^{\prime}=\frac{\xi_1}{\gamma_N\gamma_5(1+\gamma_4)(2+\bar{\pi})}>0$ and the second inequality holds due to the fact $\alpha_{k,0}\in (0,1]$ and $\pi_k$ is bounded by $\bar{\pi}$. 
%
%
It further implies that
\begin{equation*}
j \leq  \log_\gamma\frac{\xi^{\prime}\Delta \nu^2}{\gamma_N^2(1+\gamma_4)} \leq j_N,
\end{equation*}
where $j_N:= \left \lceil \log_\gamma\left( \frac{\xi^{\prime}\Delta \nu^2}{\gamma_N^2(1+\gamma_4)} \right) \right\rceil$. 
It is obviously that decrease condition \eqref{decrease2} is not satisfied when $j=j_N$. Therefore, the iteration number of backtracking subroutine $j_k$ is upper bounded by $j_N$.

Combining \eqref{predgapttpred} in Lemma \ref{sigmakbound} and \eqref{tpredbound1} in Lemma \ref{tpredbound}, we obtain
\begin{equation}\label{tkpk}
\text{pred}_k (d_k) \overset{\rm{\eqref{predgapttpred}}}\geq \gamma_3\text{tpred}_k (t_k)
\overset{\rm{\eqref{tpredbound1}}} \geq \frac{\gamma_3}{2}\delta\|p_k\|^2.
\end{equation}
So, the reduction amount of the penalty function can be expressed as follows
\begin{align*}
&\phi(x_{k+1},y_{k+1};\pi_k)-\phi(x_k,y_k;\pi_k)\nonumber\\
&\leq -\eta \alpha_k \text{pred}_k(d_k) \overset{\rm{\eqref{tkpk}}} \leq -\frac{\gamma_3}{2} \alpha_{k,j-1}\eta \gamma\delta\|p_k\|^2  \overset{\rm{\eqref{anohold}}}
\leq -\frac{\gamma_3}{2} \cdot \frac{\xi_1\eta \gamma \delta \|p_k\|^2}{\gamma_5(2+\pi_k)\|d_k\|}\nonumber\\
& \overset{\rm{\eqref{dktk}}} \leq -\frac{\gamma_3}{2} \cdot \frac{\xi_1\eta \gamma \delta \|p_k\|^2}{\gamma_5\gamma_N(2+\bar{\pi})( 1+\gamma_4 )\|p_k\|}
\leq -\frac{\eta\gamma }{2}\gamma_3\xi^{\prime}\delta \Delta.
\end{align*}
By combining the two cases, we conclude that
\begin{align*}
&\phi(x_{k+1},y_{k+1};\pi_k)-\phi(x_k,y_k;\pi_k) \nonumber\\
&\leq -\frac{\eta}{2}\gamma_3\min \left\{ \gamma\xi^{\prime}\delta \Delta , \frac{3}{4}\delta, \frac{1}{\gamma_N\gamma_D^{\prime}\gamma_g } \delta^3, \frac{\tau y_{\text{min}}  }{(1+\gamma_4)\gamma_N}\delta \Delta \right\}.
\end{align*}
Then, the proof is then complete.
\end{proof} 

\begin{lemma}\label{AYhyck}
  Assume that assumptions (A1)-(A3) hold.
  For any given $\epsilon$, there exists an iteration index $K_1$ such that for all iterations $k\geq K_1$, it holds that
\begin{equation}\label{AYhyck1}
   \left\| 
    \begin{pmatrix}
      A_k \\
      Y_k 
    \end{pmatrix}
    (h_k+y_k)
    \right\|< \epsilon.
\end{equation}
\end{lemma}
\begin{proof}

We prove this result by contradiction. Suppose there exist an $\epsilon_0>0$ and an infinite subsequence $\{k_q\}_{q=1}^{\infty}$ such that the corresponding iterate$ 
\begin{pmatrix}
x_{k_q}\\
y_{k_q}
\end{pmatrix}$ lies in the set S, where $S$ is defined as follows
\begin{equation}
S:=\left\{\begin{pmatrix}
x\\
y
\end{pmatrix}:
   \left\| 
    \begin{pmatrix}
      A(x) \\
      Y 
    \end{pmatrix}
    (h(x)+y)
    \right\|\geq \epsilon_0 \right\}. 
    \end{equation}

Since the infinite subsequence $\{k_q\}_{q=1}^{\infty}$ contains infinitely many sufficiently large indices $k_q$, without loss of generality, we may restrict our attention to those sufficiently large $k_q$ in the subsequent analysis.

Consider $\begin{pmatrix}
x_{k_q}\\
y_{k_q}
\end{pmatrix} \in S$. We can deduce that sequence $\{d_{k_q}\}$ is bounded due to the fact that $ \|p_{k_q}\|\leq \Delta $ is satisfied when $k_q$ is sufficiently large and sequences $\{y_{k_q}\}$ and $\{h_{k_q}\}$ are bounded. 

From the idea of Lemma 3.8 in reference \cite{Curtis2010}, we know that for all $k$, there exists a constant $\bar{\alpha}>0$ such that $\alpha_k\leq \bar{\alpha}$.


By Lemma \ref{ared}, we know that the backtracking line search fails to satisfy the decrease condition if
\begin{equation*}
\alpha_{k_q} \geq \frac{\xi_1}{\gamma_5(2+\pi_{k_q})\|d_{k_q}\|} \geq \frac{\xi_1}{\gamma_5\gamma_d(2+\bar{\pi})}
\end{equation*}
holds. Here, $\gamma_d>0$ denotes an upper bound of the sequence $\{d_k\}$. So
\begin{equation}\label{ainf}
\alpha_{k_q} \geq \alpha_{\text{inf}} > 0,
\end{equation}
where $\alpha_{\text{inf}} = \gamma \min\left\{\bar{\alpha},\frac{\xi_1}{\gamma_5\gamma_d(2+\bar{\pi})} \right\}$
is a constant independent of $k$.

By virtue of \eqref{npredboun} and the fact that the iterates 
$\begin{pmatrix}
x_{k_q}\\
y_{k_q}
\end{pmatrix}$ lie in the set $S$, we can derive that 
\begin{align}\label{epsilon0}
 \text{pred}_k(d_{k_q}) &\geq \rho \pi_{k_q} \text{npred}_k(n_{k_q})
 \overset{\rm{\eqref{npredboun}}}\geq \frac{\rho \gamma_n\pi_{k_q}}{6\gamma_c} \times \frac{\left\| 
    \begin{pmatrix}
      A_{k_q} \\
      Y_{k_q} 
    \end{pmatrix}
    (h_{k_q}+y_{k_q})
    \right\|^2}
    {\left\| 
    \begin{pmatrix}
      A_{k_q}^T & Y_{k_q} 
    \end{pmatrix}
    \right\|^2 }
    \geq\frac{\rho \pi_{k_q}\gamma_n}{6\gamma_c\gamma_{\text{max}}^2}\epsilon_0^2.
\end{align}

With respect to $ \tilde{\phi}$, we see that it is bounded below and monotonically decreasing relying on the definition of $ \tilde{\phi}$, the conclusion from Lemma \ref{ykbound} that $\phi$ is bounded below, and the fact that $\pi_k$ has an upper bound of $\bar{\pi}$.

From the hypothesis, we know that there exist infinitely many iterates $\begin{pmatrix}
x_{k_q}\\
y_{k_q}
\end{pmatrix}$ contained in the set $S$. For these iterations, \eqref{tildephi2}, \eqref{ainf}, and \eqref{epsilon0} imply that for each such iterate, there exists a constant $\gamma_n^{\prime}>0$ such that
\begin{align*}
 \tilde{\phi}(x_{k_q}+\alpha_{k_q}d_x,y_{k_q}+\alpha_{k_q}d_y;\pi_{{k_q}+1})
&\leq \tilde{\phi}(x_{k_q},y_{k_q};\pi_{k_q})-\frac{1}{\pi_{k_q}}\eta \alpha_{k_q} \text{pred}_k(d_{k_q}) \nonumber\\
& \overset{\rm{\eqref{epsilon0}}}\leq \tilde{\phi}(x_{k_q},y_{k_q};\pi_{k_q})-\eta \alpha_{\text{inf}} \frac{1}{\pi_{k_q}}\gamma_n^{\prime} \pi_{k_q}\epsilon_0^2\nonumber\\
&= \tilde{\phi}(x_{k_q},y_{k_q};\pi_{k_q})-\eta \alpha_{\text{inf}} \gamma_n^{\prime} \epsilon_0^2
\end{align*}
where $\gamma_n^{\prime}=\frac{\rho\gamma_n}{6\gamma_c \gamma_{\text{max}}^2} >0$.
so $ \tilde{\phi}$ is reduced by at least a positive constant amount. Thus, this contradicts the fact that $ \tilde{\phi}$ is bounded below and monotonically decreasing. This proof is then complete.
\end{proof}

\subsection{Global Analysis of Barrier Problem}
In this section, we establish global convergence of the SODIPA algorithm for the barrier problem \eqref{barr} with a fixed barrier parameter $\mu$. First, we prove that the line search terminates in a finite number of iterations, implying that the large-value case cannot occur infinitely often. Additionally, we show that once the inner loop enters the small-value case defined by $|s_k| \geq \sqrt{\frac{1}{1+\Delta^2}}$ (i.e., $\|p_k\| \leq \Delta$), the iterate $z_{k+1}=z_k+d_k$ generated by the algorithm is a $\mu$-approximate SOSP for the barrier problem \eqref{barr}. We begin with the definition of a $\mu$-approximate second-order stationary point for the barrier problem \eqref{barr}, as follows.

\begin{definition}\label{defination1}
A point $z$ is called an $\mu$-approximate first-order stationary point ($\mu$-FOSP) of barrier problem \eqref{barr} if it together with some $\lambda \in \mathbf{R}^{n}$ satisfies
\begin{subequations}
 \begin{align} \label{barrifirst}
     & \left\| h(x)+y\right\| \leq O(\mu),   \\
     & \left\| g(x) + A(x)\mu Y^{-1}e\right\| \leq O(\mu) \label{barrifirst2}.                       
 \end{align}
\end{subequations}
\end{definition}

\begin{definition}\label{defination2}
A point $z$ is called an $\mu$-approximate second-order stationary point ($\mu$-SOSP) of problem \eqref{barr} if it together with some $\lambda \in \mathbf{R}^{n}$ satisfies
\begin{align} \label{barrisecond}
 \lambda_{\text{min}} \left(W(z)_{\mathcal{T}(z)}\right)  \geq O(-\sqrt{\mu}), 
 \end{align}
where $\mathcal{T}(z)$ is define as
\begin{equation*}
\mathcal{T}(z):=\left\{ \begin{pmatrix}
w&v
\end{pmatrix}\in \mathbf{R}^{n+m} \mid \begin{pmatrix}
A(x)^T & I
\end{pmatrix}
\begin{pmatrix}
w\\
v
\end{pmatrix} = 0 \right\}.
\end{equation*}
\end{definition}

Next, We provide an upper bound of $g_k^N$ for preparation in the following lemma.
\begin{lemma}\label{gkNbound}
Suppose that assumptions (A2)-(A3) hold. If $\bar{g}_k^N \neq 0$, and $\|p_k\| \leq \Delta \leq \sqrt{2}/2$, then we have
    \begin{equation}\label{gkNDelta}
        \|\bar{g}_k^N\| \leq 2 ( {\gamma}^{\prime}_M+\delta) \Delta.
    \end{equation}
\end{lemma}
\begin{proof}
From Lemma \ref{optimality condition1}, it follows that $\theta_k-\delta >0$. Moreover, together with \eqref{optimality condition2.3} in Lemma \ref{optimality condition2}, we are able to establish an upper bound for $\theta_k-\delta$ as follows
\begin{equation}\label{gkNbound1}
\theta_k-2\delta  =- (\bar{g}_k^N)^T p_k \leq \|\bar{g}_k^N\|\|p_k\| \leq \Delta \|\bar{g}_k^N\|
\end{equation}
Define a univariate function $q(r) = r^2 + (\bar{g}_k^N M_k^N (\bar{g}_k^N)^T/ \|\bar{g}_k^N\|^2+\delta)r  - \|\bar{g}_k^N\|^2$. Moreover, Furthermore, we easily conclude that  $q(r)=0$ has two real roots with opposite signs, and we denote the positive one by $r_2$. Employing the above inequality $\theta_k-2\delta > 0$, we have $\theta_k-2\delta \geq r_2$. Furthermore, it follows that 
\begin{equation*}
r_2 \leq \theta_k-2\delta \overset{\rm{\eqref{gkNbound1}}} \leq  \Delta \|\bar{g}_k^N\|,
\end{equation*}
which implies that 
\begin{equation*}
        q\left(\Delta \|\bar{g}_k^N\|\right) =
        \Delta^2\|\bar{g}_k^N\|^2+ (\bar{g}_k^N M_k^N (\bar{g}_k^N)^T/ \|\bar{g}_k^N\|^2+\delta) \Delta\|\bar{g}_k^N\|-\|\bar{g}_k^N\|^2\geq 0.
\end{equation*}
 After some algebra, we obtain
\begin{eqnarray*}
        \|\bar{g}_k^N\|
         \leq \frac{(\bar{g}_k^T M_k^Ng_k / \|\bar{g}_k^N\|^2+ \delta) \Delta}{1-\Delta^2} 
         \leq \frac{(\|M_k^N\| +\delta)\Delta}{1-\Delta^2}
         \leq 2 ( {\gamma}^{\prime}_M+\delta) \Delta,
\end{eqnarray*}
where the last inequality follows from $\Delta \leq \sqrt{2}/2$ and the existence of a constant ${\gamma}^{\prime}_M>0$ such that $ \|M_k^N\| \leq {\gamma}^{\prime}_M$.
\end{proof}

The following lemma establishes an upper bound for the norm of the Lagrangian gradient at $z_{k+1}$.
\begin{lemma}\label{firstcondition1}
Suppose that assumptions (A1)-(A5) hold. if $\bar{g}_k^N \neq 0$, and $\|p_k\| \leq \Delta$, then
\begin{equation}\label{first1}
\left\| g_{k+1} + A_{k+1}\mu Y_{k+1}^{-1}e\right\| \leq  2\xi_3(1+\mu)\|d_k\|+  2\gamma_N ( {\gamma}^{\prime}_M+\delta) \Delta.
\end{equation}
\end{lemma}
\begin{proof}
$N_k$ is an orthogonal basis matrix for the null space of $\begin{pmatrix}   
A_k^T & I_k
\end{pmatrix}$. 
Then 
\begin{equation}\label{NxNy}
\begin{pmatrix}   
A_k^T & I_k
\end{pmatrix} N_k=A_k^T N_x+N_y= 0.
\end{equation}
In order to obtain the lower bound of $\left\| \nabla f_{k+1} + A_{k+1}\mu Y_{k+1}^{-1}e\right\|$, we begin with the following analysis.
\begin{align*}
\|\bar{g}_k^N\| &\overset{\rm{\eqref{defgk}}} 
  =\left\|\begin{pmatrix}
    g_k + B_k n_x \\
    -\mu ( e - Y_k^{-1} n_y )
  \end{pmatrix}^T  \hat{N_k}\right\| \nonumber\\
  &= \left\|(g_k + B_k n_x )^T N_x-\mu(e - Y_k^{-1} n_y)^TY_k^{-1}N_y\right\| \nonumber\\
  &\overset{\rm{\eqref{NxNy}}}= \left\|g_k^TN_x+\mu e^TY_k^{-1}A_k^T N_x+n_x^TB_k  N_x+\mu n_y^TY_k^{-2}N_y\right\|\nonumber\\
  &= \left\|\begin{pmatrix}
  g_k + A_kY_k^{-1}e & 0
  \end{pmatrix}^T
  \begin{pmatrix}
  N_x\\
  N_y
  \end{pmatrix}+
  \begin{pmatrix}
  n_x\\
  n_y
  \end{pmatrix}^T
  \begin{pmatrix}
  B_k & 0\\
  0 & \mu Y_k^{-2}
  \end{pmatrix}
    \begin{pmatrix}
  N_x\\
  N_y
  \end{pmatrix}\right\| \nonumber\\
  &\geq \left\|\begin{pmatrix}
  g_k + A_kY_k^{-1}e & 0
  \end{pmatrix}^TN_k\right\|-\left\|n_k^TM_kN_k\right\| \nonumber\\
  &\overset{\rm{\eqref{Nkbou}}}\geq  \gamma_N^{-1} \left\| g_k + A_kY_k^{-1}e\right\| -\left\|n_k^TM_kN_k\right\|,
\end{align*}
which indicates that 
\begin{equation}\label{fkAk}
\left\| g_k + A_kY_k^{-1}e\right\| \leq \gamma_N \left(\|\bar{g}_k^N\|+ \left\|n_k^TM_kN_k\right\|\right).
\end{equation}
By the result of Lemma \ref{yawfr0}, we further derive the following inequality,
\begin{equation}\label{Yk+1}
\|Y_{k+1}^{-1}-Y_k^{-1}\|=\max_{\substack{1\le i\le m}}\left|\frac{1}{y_{k+1}^{(i)}}-\frac{1}{y_k^{(i)}}\right| = \max_{\substack{1\le i\le m}} \frac{|y_k^{(i)}-y_{k+1}^{(i)}|}{y_k^{(i)}y_{k+1}^{(i)}} \leq \frac{\|y_{k+1}-y_k\|}{y_{\text{min}}^2}.
\end{equation}
The Lipschitz continuity of $ g(x)$ and $A(x)$ with Lipschitz constants $L_g$ and $L_A$, together with the above results, yields that
\begin{align}\label{fk+1Ak+1}
&~\left\| g_{k+1} + A_{k+1}\mu Y_{k+1}^{-1}e\right\|\nonumber\\
\leq &~\left\| g_k + A_kY_k^{-1}e\right\|+\|g_{k+1}-g_k+A_{k+1}\mu Y_{k+1}^{-1}e-A_k \mu Y_k^{-1}e\|\nonumber\\
\overset{\rm{\eqref{fkAk}}} \leq &~ \gamma_N \left(\|\bar{g}_k^N\|+ \left\|n_k^TM_kN_k\right\|\right)+ \|g_{k+1}-g_k\|+\|A_{k+1}\mu Y_{k+1}^{-1}e-A_k \mu Y_k^{-1}e\|\nonumber\\
\leq &~\|A_{k+1}\mu Y_{k+1}^{-1}e-A_k\mu Y_{k+1}^{-1}e\|+\|A_k \mu Y_{k+1}^{-1}e-A_k\mu Y_k^{-1}e\|+\gamma_N \|\bar{g}_k^N\|\nonumber\\
 &~+ \gamma_N \left\|n_k^TM_kN_k\right\|+ \|g_{k+1}-g_k\|\nonumber\\
\leq &~  2\gamma_N ( {\gamma}^{\prime}_M+\delta) \Delta+\gamma_N^2 \gamma_M\|n_k\| +L_g \|d_x\|+ \mu \|A_{k+1}-A_k\| \|Y_{k+1}\| \|e\| \nonumber\\
 &~+  \mu \|Y_{k+1}^{-1}-Y_k^{-1}\| \|A_k\|\|e\|\nonumber\\
\overset{\rm{\eqref{Yk+1}}} \leq &~  2\gamma_N \left( {\gamma}^{\prime}_M+\delta\right) \Delta+ \gamma_N^2 \gamma_M\|n_k\|+\left(L_g+\mu mL_A\|Y_{k+1}\|\right) \|d_x\|+\frac{\mu m}{y_{\text{min}}^2} \|A_k\| \|d_y\|\nonumber\\
 \leq &~ \left(\gamma_N^2 \gamma_M+L_g+\mu m\gamma_yL_A+\frac{\mu m\gamma_A}{y_{\text{min}}^2} \right)\|d_k\|+  2\gamma_N ( {\gamma}^{\prime}_M+\delta) \Delta\nonumber\\
 \leq &~2\xi_3(1+\mu)\|d_k\|+  2\gamma_N ( {\gamma}^{\prime}_M+\delta) \Delta
\end{align}
where $\gamma_A$, $\gamma_y>0$ are constants satisfying $\|A_k\|\leq \gamma_A$ and $\|y_k\|\leq\gamma_y$ for all $k$. The constant $\xi_3$ is defined by $\xi_3:=\max\left\{L_g, \gamma_N^2 \gamma_M, m\gamma_yL_A, \frac{ m\gamma_A}{y_{\text{min}}^2}\right\}$. Inequality \eqref{fk+1Ak+1} therefore concludes the proof.
\end{proof}
In the following lemma, we establish that the smallest eigenvalue of the Hessian of the Lagrangian function at $z_{k+1}$ has a lower bound over the constraint tangent space. 
\begin{lemma}\label{secondcondition1}
Suppose that assumptions (A1)-(A5) hold. if $\|p_k\| \leq \Delta$, then we can get that
\begin{align}\label{second1}
W_{k+1} \succeq &~
-\left(2\gamma_N^2 ({\gamma}^{\prime}_M+\delta)\Delta^2 +\gamma_N^2\delta+ \xi_4\|d_k\| \right)I_{m+n}
\end{align}
holds in the constraint tangent space $\mathcal{T}(z)$.
\end{lemma}
\begin{proof}
 First, 
the optimality condition \eqref{optimality condition1.1} in Lemma \ref{optimality condition1} and Lemma \ref{relationship} implies that
\begin{equation*}
M_k^N +\theta_k I_{m+n} = \begin{pmatrix}
N_x\\
N_y
\end{pmatrix}^T
\begin{pmatrix}
B_k &0\\
0& \mu Y_k^{-2} 
\end{pmatrix}
\begin{pmatrix}
N_x\\
N_y
\end{pmatrix}+\theta_k  I_{m+n}
\succeq 0.
\end{equation*}
The left and right sides of the inequality are premultiplied by $p^T$ and postmultiplied by $p$, respectively, and we obtain
\begin{equation*}
t \begin{pmatrix}
B_k &0\\
0&   \mu Y_k^{-2}
\end{pmatrix}
t +\theta_k \|p\|^2 =
t^T \left(\begin{pmatrix}
B_k &0\\
0&  \mu Y_k^{-2} 
\end{pmatrix}+\frac{\theta_k \|p\|^2}{\|t\|^2}  I_{m+n} \right)t
\geq  0.
\end{equation*}
It follows from the definition of $N_k$ that $\begin{pmatrix}
A_k^T & I
\end{pmatrix} t=
\begin{pmatrix}
A_k^T & I
\end{pmatrix}N_k p=0$. Combining this with the arbitrariness of $p$, we can conclude that
\begin{equation*}
\begin{pmatrix}
B_k &0\\
0&   \mu Y_k^{-2}
\end{pmatrix}+\frac{\theta_k \|p\|^2}{\|t\|^2} I_{m+n} \succeq0
\end{equation*}
holds in the constraint tangent space $\mathcal{T}(z)$. By further applying the conclusion from \eqref{gkNbound1}, we can derive
\begin{align}\label{Bklower}
W_k  &\succeq -\frac{\theta_k \|p\|^2}{\|t\|^2}  I_{m+n} \overset{\rm{\eqref{Nkbou}}}\succeq -\frac{\gamma_N^2\theta_k \|p\|^2}{\|p\|^2} I_{m+n}
\overset{\rm{\eqref{gkNbound1}}}
\succeq -\gamma_N^2\left( \Delta \|\bar{g}_k^N\| + \delta\right)  I_{m+n} \nonumber\\
&\succeq -2\gamma_N^2 ({\gamma}_M^{\prime}+\delta)\Delta^2  I_{m+n}-\gamma_N^2\delta I_{m+n}.
\end{align}
In addition, for $Y_k$ we have the following result.
\begin{align}\label{Yk2bound}
\|Y_{k+1}^{-2}-Y_k^{-2}\|&=\max_{\substack{1\le i\le m}}\left|\frac{1}{\left(y_{k+1}^{(i)}\right)^2}-\frac{1}{\left(y_k^{(i)}\right)^2}\right| = \max_{\substack{1\le i\le m}} \frac{\left|\left(y_k^{(i)}\right)^2-\left(y_{k+1}^{(i)}\right)^2 \right|}{\left(y_k^{(i)}\right)^2 \left(y_{k+1}^{(i)}\right)^2}\nonumber\\
&\leq \max_{\substack{1\le i\le m}} \frac{\left|y_k^{(i)}+y_{k+1}^{(i)}\right|}{\left(y_k^{(i)}\right)^2 \left(y_{k+1}^{(i)}\right)^2} \|y_{k+1}-y_k\| \leq \frac{2\gamma_y}{y_{\text{min}}^4}\|y_{k+1}-y_k\|
\end{align}
where $\gamma_y$ is defined in Lemma \ref{firstcondition1}.
Thus, using the Lipschitz continuous of $B_k$ with Lipschitz constant $L_B$ and inequality \eqref{Yk2bound}, we obtain
\begin{align}\label{Wkbound}
\|W_{k+1}-W_k\| &\leq \|B_{k+1}-B_k\| +\mu\|Y_{k+1}^{-2}-Y_k^{-2}\|\nonumber\\
&\leq L_B\|x_{k+1}-x_k\|+ \frac{2\gamma_y}{y_{\text{min}}^4}\|y_{k+1}-y_k\|\nonumber\\
& \leq \left(L_B+\frac{2\gamma_y}{y_{\text{min}}^4}\right)\|d_k\|,
\end{align}
where the last inequality follows from the fact that $z_{k+1}=z_k+d_k$ provided that  $\|p_k\| \leq \Delta$. To bound $W_{k+1}$, we have
\begin{align*}
W_{k+1}\succeq &~W_k -\|W_{k+1}-W_k\| I_{m+n}\nonumber\\
\overset{\rm{\eqref{Bklower}}}\succeq &~ -2\gamma_N^2 ({\gamma}^{\prime}_M+\delta)\Delta^2 I_{m+n}-\gamma_N^2\delta  I_{m+n}-\left(L_B+\frac{2\gamma_y}{y_{\text{min}}^4}\right)\|d_k\| I_{m+n}\nonumber\\
\succeq &~ -\left(2\gamma_N^2 ({\gamma}^{\prime}_M+\delta)\Delta^2 +\gamma_N^2\delta+ \xi_4\|d_k\| \right)I_{m+n},
\end{align*}
where $\xi_4=L_B+\frac{2\gamma_y}{y_{\text{min}}^4}$. The inequality holds in the constraint tangent space $\mathcal{T}(z)$ for all feasible $z$. This completes the proof.
\end{proof}

Next, we present the main result for the barrier problem.
\begin{theorem}\label{theorem1}
Suppose that assumptions (A1)-(A5) hold. Let $\delta=\sqrt{\mu}$, $\Delta=\mu$ and $\nu\in (0,1/2)$. Then, for the fixed $\mu$, the following statements hold:
\begin{itemize}
\item[(1)] The inner-loop of Algorithm \ref{Alg1} requires at most $\widetilde{O}(\mu^{-3/2})$ iterations to enter the small-value case (i.e., $\|p_k\| < \Delta$), and is also the iteration complexity of the inner-loop algorithm. 
    
\item[(2)] The next iterate $z_{k+1}$ after entering the small-value case is already a $\mu$-approximate SOSP of the barrier problem \eqref{barr}.
\end{itemize}
\end{theorem}
\begin{proof}
Because we take $\delta=\sqrt{\mu}$ and $\Delta=\mu$, by Lemma \eqref{ared}, we immediately obtain that merit function decreases at least 
\begin{align*}
& \phi(x_{k+1},y_{k+1};\pi_k)-\phi(x_k,y_k;\pi_k)\nonumber\\
& \leq -\frac{\eta}{2}\gamma_3\min \left\{ \gamma\xi^{\prime}\delta \Delta , \frac{3}{4}\delta, \frac{1}{\gamma_N\gamma_D^{\prime}\gamma_g } \delta^3, \frac{\tau y_{\text{min}}  }{(1+\gamma_4)\gamma_N}\delta \Delta \right\} \nonumber\\
& = -\frac{\eta}{2} \gamma_3\min \left\{\gamma\xi^{\prime}\mu^{3/2}, \frac{3}{4}\mu^{1/2}, \frac{1}{\gamma_N\gamma_D^{\prime}\gamma_g }\mu^{3/2}, \frac{\tau y_{\text{min}}  }{(1+\gamma_4)\gamma_N}\mu^{3/2}\right\}\nonumber\\
& \leq -\frac{\eta}{2} \gamma_3\min \left\{\gamma\xi^{\prime}, \frac{1}{\gamma_N\gamma_D^{\prime}\gamma_g }, \frac{\tau y_{\text{min}}  }{(1+\gamma_4)\gamma_N}\right\}\mu^{3/2}
\end{align*}
for the large-step case, and the iteration for the backtracking line search is at most
\begin{equation*}
j_N=\left \lceil \log_\gamma\left( \frac{\xi^{\prime}\Delta\nu^2}{\gamma_N^2(1+\gamma_4)} \right) \right\rceil =\left \lceil \log_\gamma\left( \frac{\xi^{\prime}\mu\nu^2}{\gamma_N^2(1+\gamma_4)} \right) \right\rceil.
\end{equation*}
Note that merit function $\phi(x_k,y_k;\pi_k)$ is bounded by $\phi_{\text{min}}$ by the Lemma \ref{ykbound}. To
conclude note if the algorithm has not terminated across iterations $0,1,...,K$, then letting $z_k$ be the
$k$th iterate,
\begin{align*}
\phi(x_0,y_0;\pi_0)-\phi_{\text{min}} &\geq \sum_{k=0}^{K-1} \left( \phi(x_k,y_k;\pi_k)-\phi(x_{k+1},y_{k+1};\pi_{k+1}) \right)\nonumber\\
&\geq K \times \frac{\eta}{2} \gamma_3\min \left\{\gamma\xi^{\prime}, \frac{1}{\gamma_N\gamma_D^{\prime}\gamma_g }, \frac{\tau y_{\text{min}}  }{(1+\gamma_4)\gamma_N}\right\}\mu^{3/2}
\end{align*}
rearranging to bound $K$. Furthermore, the number of iterations for large-step case is upper bounded by 
\begin{equation*}
        O\left(\frac{2}{\eta\gamma_3}\max\left\{ \gamma_N\gamma_D^{\prime}\gamma_g, \frac{1}{\gamma\xi^{\prime}}, \frac{(1+\gamma_4)\gamma_N}{\tau y_{\text{min}}  } \right\} \left \lceil \log_\gamma\left(\frac{\xi^{\prime}\mu\nu^2}{\gamma_N^2(1+\gamma_4)} \right) \right\rceil (\phi(x_0,y_0;\pi_0)-\phi_{\text{min}}) \mu^{-3/2}\right),\nonumber\\
    \end{equation*}
which is also the iteration complexity of the inner-loop algorithm. Thus, statement (1) holds, and the proof of the statement (2) is as follows.

From \eqref{AYhyck1} in Lemma \ref{AYhyck} and Assumption (A5), we can obtain that
\begin{equation*}
\hat{\sigma}\|h_k+y_k\|  \overset{\rm{\eqref{minsv}}}\leq
 \sigma_{\min} \left(\begin{pmatrix}   
A_k^T &Y_k
\end{pmatrix}\right) \|h_k+y_k\|\leq 
\left\| 
    \begin{pmatrix}
      A_k \\
      Y_k 
    \end{pmatrix}
    (h_k+y_k)
    \right\|< \epsilon.
\end{equation*}
By using the two sides of the above inequality, we can derive an upper bound of $d_k$ as follows
\begin{equation}\label{dkmu}
\|d_k\|  \leq \gamma_N \Delta +\kappa_u\|D_k^{-1}\| \|h_k+y_k\| \leq (\gamma_N+\kappa_u \gamma_D)\mu,
\end{equation}
where $\epsilon=\hat{\sigma}\mu>0$. Here, we note that by statement (1) of this theorem, the algorithm performs at least $O(\mu^{-3/2})$ iterations before entering the small-value case. For sufficiently small $\mu$, this number exceeds the index $K_1$ in Lemma \ref{AYhyck}. Thus, when the algorithm reaches the small-value case, Lemma \ref{AYhyck} is applicable with $\epsilon=\hat{\sigma}\mu$.

By virtue of \eqref{first1} in Lemma \ref{firstcondition1}, we conclude that once the inner-loop algorithm terminates,
\begin{align*}
\left\| g_{k+1} + A_{k+1}\mu Y_{k+1}^{-1}e\right\|
&\leq  2\xi_3(1+\mu)\|d_k\|+  2\gamma_N ( {\gamma}^{\prime}_M+\delta) \Delta\nonumber\\
&\overset{\rm{\eqref{dkmu}}} \leq 2(\xi_3^{\prime}+  +  2\gamma_N {\gamma}^{\prime}_M) \mu +2\gamma_N\mu^{3/2}+2\xi_3^{\prime}\mu^2\nonumber\\
&= O(\mu),
\end{align*}
where $\xi_3^{\prime}:=\xi_3 (\gamma_N+\kappa_u \gamma_D) $. Similarly, it follows from \eqref{second1} in Lemma \ref{secondcondition1} that 
\begin{align*}
\lambda_{\text{min}} (W_{k+1})_{\mathcal{T}(z)}
& \geq -\left(2\gamma_N^2 ({\gamma}^{\prime}_M+\delta)\Delta^2 +\gamma_N^2\delta+ \xi_4\|d_k\| \right)\nonumber\\
& \overset{\rm{\eqref{dkmu}}} \geq  -\gamma_N^2\sqrt{\mu}-\xi_4^{\prime}\mu-2\gamma_N^2{\gamma}^{\prime}_M\mu^2-2\gamma_N^2\mu^{5/2}\nonumber\\
&= \Omega(-\sqrt{\mu}),
\end{align*}
where $\xi_4^{\prime}:=\xi_4 (\gamma_N+\kappa_u \gamma_D) $.
Therefore, by Definition \ref{defination1} and Definition \ref{defination2}, we have that the iterate point $z_{k+1}$ is a $\mu$-approximate SOSP of the barrier problem \ref{barr}. Then, the proof is complete.
\end{proof}

\subsection{Global Analysis of overall algorithm}
In this section, we present the main results for the overall algorithm, where SODIPA is run for reducing values of the barrier parameter $\mu$. 

\begin{theorem}\label{theorem2}
Suppose that assumptions (A1)-(A5) hold. Then, when the barrier parameter is sufficient small, that is $\mu=\epsilon$, as a direct consequence of the results for the barrier problem \eqref{barr}, the iterate $x_{k+1}$ obtained from the inner loop is a $\epsilon$-approximate SOSP of the original inequality constrained optimization problem \eqref{ori}.
\end{theorem}
\begin{proof}
To begin with, it follows from \eqref{lambda} that $\lambda_{k+1}$ is the least squares estimate
\begin{equation*}
\lambda_{k+1}=\arg \min_\lambda \left \|\begin{pmatrix}
g_{k+1} \\
-\mu e
\end{pmatrix} +\begin{pmatrix}
A_{k+1}\\
Y_{k+1}
\end{pmatrix}\lambda
\right\|^2.
\end{equation*}
Thus, $\lambda_{k+1}$ does not exactly satisfy condition \eqref{Lagrad2}. Let $\bar{\lambda}=\mu Y_{k+1}^{-1}e$, We have known that
\begin{equation*}
\left\| g_{k+1} + A_{k+1}\bar{\lambda}\right\| \leq O(\epsilon)
\end{equation*}
holds from Theorem \ref{theorem1}. Hence, when taking $\lambda=\bar{\lambda}$ in the least squares problem, the total residual reads as
\begin{equation*}
\sqrt{\|g_{k+1}+A_{k+1}\bar{\lambda}\|^2 + \left\| -\mu e+ Y_{k+1}\bar{\lambda} \right\|^2}\leq O(\epsilon)
\end{equation*}
Since $\lambda_{k+1}$ is the optimal solution to this least squares problem, its residual is no larger than that of any feasible point. So we have 
\begin{equation*}
\left \|\begin{pmatrix}
g_{k+1} \\
-\mu e
\end{pmatrix} +\begin{pmatrix}
A_{k+1}\\
Y_{k+1}
\end{pmatrix}\lambda_{k+1}
\right\| \leq  O(\epsilon),
\end{equation*}
which further implies that 
\begin{equation*}
\|-\mu e+Y_{k+1}\lambda_{k+1}\| \leq  O(\epsilon).
\end{equation*}
Combined with the invertibility of $Y_{k+1}$ and $y_k^{(i)}\geq y_{\text{min}}$, we derive that 
\begin{equation}\label{error}
\|\lambda_{k+1}-\mu Y_{k+1}^{-1}e\| \leq  O(\epsilon).
\end{equation}
Subsequently, we naturally conclude that
\begin{align*}
&\left\| g_{k+1} + A_{k+1}\lambda_{k+1}\right\| \\
&\leq \left\|g_{k+1} + A_{k+1}\lambda_{k+1}- ( g_{k+1}+ A_{k+1}\mu Y_{k+1}^{-1}e) \right\|+\|g_{k+1}+ A_{k+1}\mu Y_{k+1}^{-1}e \|\\
&\leq \left\|  A_{k+1}(\lambda_{k+1}-  \mu Y_{k+1}^{-1}e) \right\|+\| g_{k+1}+ A_{k+1}\mu Y_{k+1}^{-1}e \|\\
&\leq O(\epsilon).
\end{align*}

For any $w\in \mathcal{T}_{org}(x)$, if follows that $A(x)^Tw=0$. Further, combined with the definition of $ \mathcal{T}(z)$, we readily obtain $(w,0)\in \mathcal{T}(z)$ and futher 
\begin{equation*}
(w,0)^TW(z)(w,0)=w^TB(x)w  \geq  -\left(\gamma_N^2\sqrt{\mu}+\xi_4^{\prime}\mu+2\gamma_N^2{\gamma}^{\prime}_M\mu^2+2\gamma_N^2\mu^{5/2}\right)\|w\|^2
\end{equation*}
holds for any vector $w\in \mathcal{T}_{org}(x)$. This yields that 
\begin{equation*}
 \lambda_{\text{min}} \left(B(x)_{\mathcal{T}_{org}(x)}\right)  
 \geq  \Omega(-\sqrt{\epsilon}).
\end{equation*}
Let $h_{k+1}+y_{k+1}=b $, where $b\in \mathbf{R}^{m} $ and $\|b\|\leq O(\epsilon)$. By the nonnegativity of $y_{k+1}$, it follows that
\begin{equation*}
h_{k+1}^{(i)}=b^{(i)}-y_{k+1}^{(i)} \leq b^{(i)} \leq \|b\| \leq O(\epsilon).
\end{equation*}
which implies that $(h^{(i)}_{k+1})^+ \leq O(\epsilon)$. Finally, we consider the complementary slackness condition. Let $\vartheta^{(i)}=\lambda_{k+1}^{(i)}-\frac{\mu}{y_{k+1}^{(i)}}$. It can be deduced from \eqref{error} that $|\vartheta^{(i)}| \leq O(\epsilon) $. Then, we obtain 
\begin{equation*}
\lambda_{k+1}^{(i)}h_{k+1}^{(i)}= \left( \frac{\mu}{y_{k+1}^{(i)}} + \vartheta^{(i)}\right)h_{k+1}^{(i)}
\end{equation*}
furthermore 
\begin{align*}
\left|\lambda_{k+1}^{(i)}h_{k+1}^{(i)}\right|&= \left|\left( \frac{\mu}{y_{k+1}^{(i)}} + \vartheta^{(i)}\right)h_{k+1}^{(i)}\right| =\left| \frac{\mu b^{(i)}} {y_{k+1}^{(i)}} -\mu +\vartheta^{(i)}h_{k+1}^{(i)} \right| \\
&\leq  \frac{\mu |b^{(i)}|} {y_{k+1}^{(i)}}+\mu +|\vartheta^{(i)}||h_{k+1}^{(i)}| \leq  \frac{\mu \|b\|} {y_{k+1}^{(i)}}+\mu +|\vartheta^{(i)}|\|h_{k+1}\|\\
& \leq  O(\mu) =O(\epsilon), 
\end{align*}
where the last inequality holds since $\{h_k\}$ is bounded and $y_k^{(i)}\geq y_{\text{min}}$.
\end{proof}
Consequently, by Definition \ref{definition3} and Definition \ref{definition4}, we establish the desired conclusion that the iterate $x_{k+1}$ generated by Algorithm \ref{Alg1} is a $\epsilon$-approximate SOSP for the inequality constrained optimization problem \eqref{ori}.

\section{Numerical Results}\label{sec4}
In this section, we present numerical results for SODIPA. All experiments are carried out on an 11th Gen Intel(R) Core(TM) i5-1135G7 @ 2.40GHz processor. The numerical code is implemented in MATLAB and run under MATLAB R2022b.
The standard starting point $x_0$ is adopted for all test problems. The initial parameters are set as $\nu=0.01$, $\eta=0.001$, $\gamma=0.5$, $\tau=0.995$, $\mu_0=1$, $\pi_0=10$, $\rho=0.01$, $\epsilon=10^{-6}$ $\delta=0.001$, $\Delta=10^{-6}$. $y_0$ is an all-ones vector (so that $Y_0=I$). The initial Lagrange multipliers are computed via the least-squares formula given as follows
\begin{equation*}
\lambda_0 
:= -\left[  
\begin{pmatrix}
 A(x_0)^T & Y_0
\end{pmatrix}
\begin{pmatrix}
 A(x_0) \\
 Y_0
\end{pmatrix}
  \right]^{-1} 
\begin{pmatrix}
 A(x_0)^T & Y_0
\end{pmatrix} 
\begin{pmatrix}
 \nabla f(x_0) \\
 -\mu e
\end{pmatrix}.
\end{equation*}

The test set consists of Hock–Schittkowski problems \cite{Hock1981} and a collection of classical constrained optimization instances with alphabetic names from the CUTE collection. It covers typical numerical challenges arising in practical applications, including poorly scaled objective and constraints, poorly scaled variables, ill-conditioning, nonregular solutions at points violating constraint qualifications, multiple local minima, and infinitely many solutions, to verify the feasibility and robustness of the proposed algorithm.

For comparison, we employ the built-in MATLAB solver fmincon with its interior-point trust-region algorithm, where MaxIterations = 10000 and MaxFunctionEvaluations = 50000. It should be emphasized that fmincon only uses a first-order KKT stopping criterion without second-order requirements. In contrast, our algorithm adopts a stricter stopping criterion, requiring the iterate to satisfy the $\epsilon$-SOSP in Definition \ref{definition4}. In other words, on the same test problem, SODIPA is compared with fmincon under a more stringent termination criterion, which should be taken into account when interpreting the results in the following table.

Table \ref{numerical table} summarizes the results for all test problems. Here, $NO$ and $NI$ denote the numbers of outer and inner iterations, respectively. $NIF$ and $NIG$ stand for the numbers of function and gradient evaluations. The symbol “–” indicates that the algorithm fails to solve the corresponding problem. All averages and summations are computed only over the subset of problems for which both algorithms succeed. Overall, among all 145 test problems, SODIPA successfully solves 136 problems and fails to converge on 9 problems, achieving a success rate of 93.8\%. In comparison, fmincon succeeds on 139 problems and fails on 6 problems, with a success rate of 95.7\%. Although SODIPA yields a slightly lower success rate, we note that both solvers encounter failures on a small set of difficult instances, and the performance gap is modest. For the problems solved successfully, SODIPA exhibits substantially fewer outer iterations than fmincon on most instances. For example, the outer iteration counts for CB2, CHACONN1, CHACONN2, GIGOMEZ1–-3, DEMYMALO, HS01, HS17, HS30, HS35, HS50, HS51, HS78, HS79, and HS95 are only single-digit numbers, whereas fmincon typically requires ten to twenty iterations. SODIPA also achieves lower function and gradient evaluation counts on a considerable number of test instances. This observation partly demonstrates that the second-order descent direction can deliver faster convergence near the solution, thereby reducing the total number of iterations. 

In terms of residual accuracy (see Table \ref{numerical table}), SODIPA achieves precision comparable to fmincon and attains even better accuracy on several test instances. Moreover, since SODIPAP enforces the second-order condition as a termination requirement, the resulting solutions enjoy stronger second-order reliability. This shows that the stringent stopping criterion used in this paper does not sacrifice accuracy.

\begin{figure}[htbp]
	\centering
	\includegraphics[width=5.55cm,height=4.8cm]{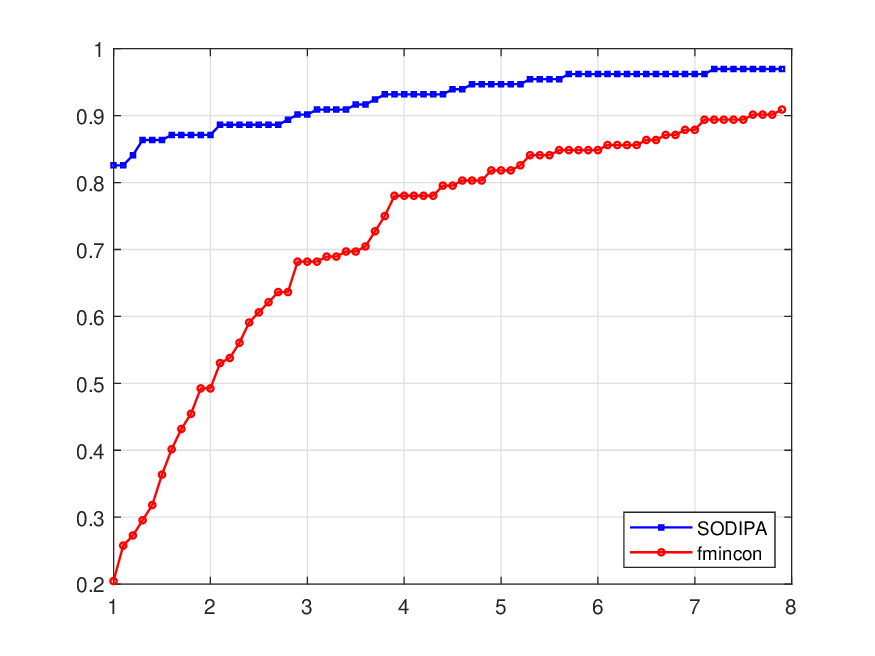}
	\quad
	\includegraphics[width=5.55cm,height=4.8cm]{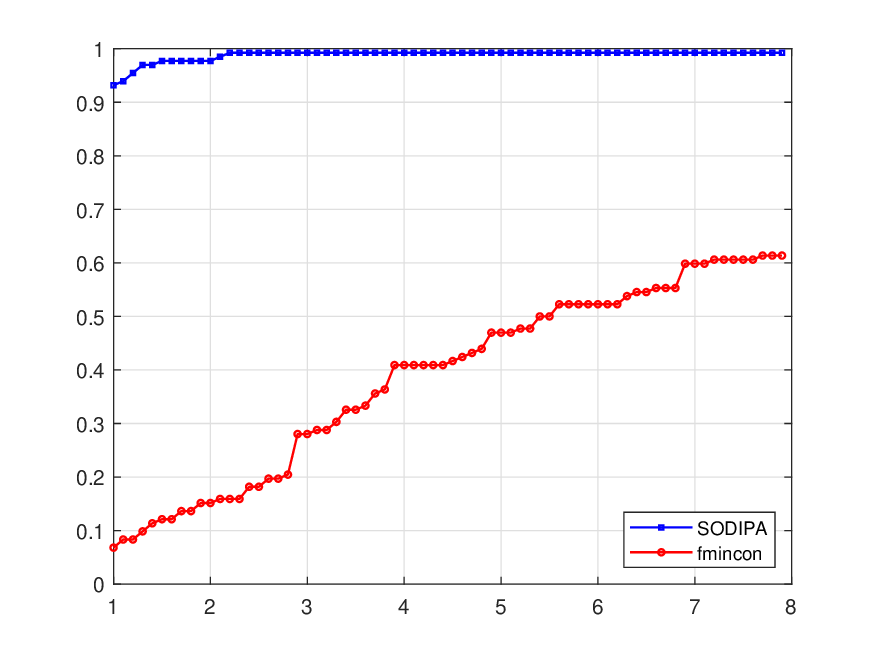} \\[0pt]
	\caption{\textcolor{black}{Performance profiles based on numbers of inter iteration evaluation $NI$ (left) and numbers of outer iteration evaluation $NO$ (right).}}\label{nino}
\end{figure}

\begin{figure}[htbp]
	\centering
	\includegraphics[width=5.55cm,height=4.8cm]{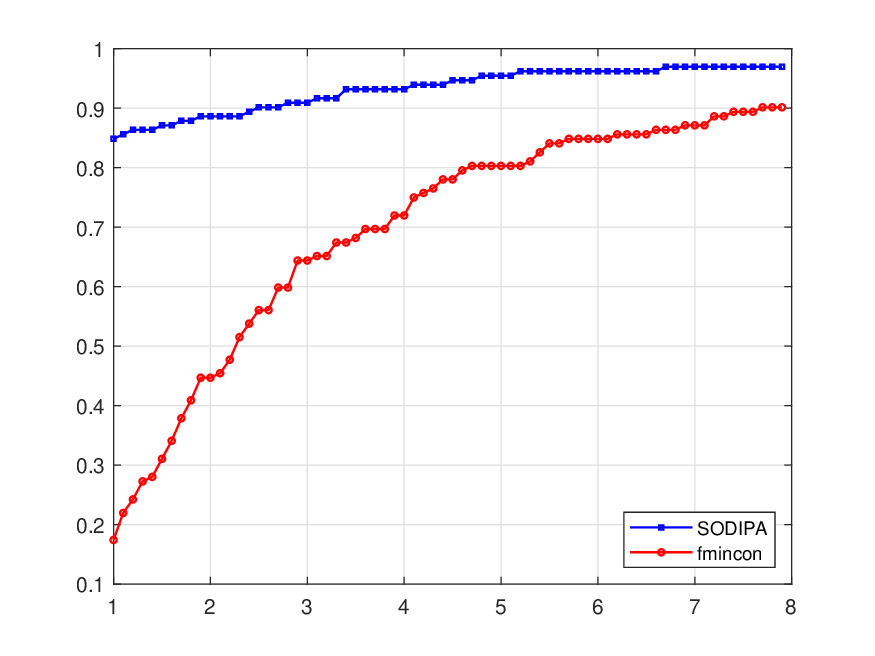}
	\quad
	\includegraphics[width=5.55cm,height=4.8cm]{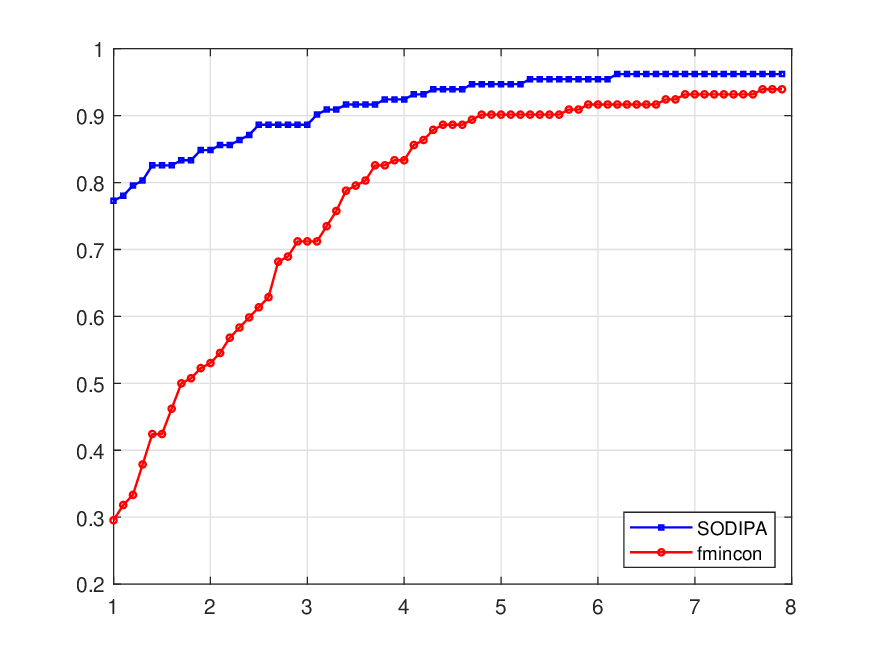} \\[0pt]
	\caption{\textcolor{black}{Performance profiles based on numbers of objective function evaluation $NIF$ (left) and numbers of objective function's gradient $NIG$ (right).}}\label{nifnig}
\end{figure}

Using logarithmic performance profiles \cite{Dolan2002}, Figures \ref{nino} and \ref{nifnig} compare the numerical performance of SODIPA and fmincon over the 145 test problems, showing that SODIPA attains competitive efficiency for a substantial fraction of instances.

\begin{center}
{
\setlength{\tabcolsep}{3pt}
\begin{longtable}{lcccccccccc}
\caption{Comparison between the Algorithm \ref{Alg1} and fmincon}\label{numerical table}
  \endfirsthead
  \multicolumn{11}{l}{Table \ref{numerical table} continued}\\
  \hline
\multirow{2}{*}{Problem} &\multicolumn{5}{c}{SODIPA}&\multicolumn{5}{c}{fmincon}\\  
            \cmidrule(lr){2-6} 
		   \cmidrule(lr){7-11}
&$NO$  &$NI$ &$NIF$ &$NIG$ &$Res$  &$NO$  &$NI$ &$NIF$ &$NIG$ &$Res$ \\
  \hline
  \endhead
  \hline
\multirow{2}{*}{Problem} &\multicolumn{5}{c}{SODIPA}&\multicolumn{5}{c}{fmincon}\\  
            \cmidrule(lr){2-6} 
		   \cmidrule(lr){7-11}
&$NO$  &$NI$ &$NIF$ &$NIG$ &$Res$  &$NO$  &$NI$ &$NIF$ &$NIG$ &$Res$\\
\hline
CB2   &3 &8 &8 &8 &7.7683e-07 &12 &13 &14 &14 &4.2529e-07 \\
  CB3   &6 &7 &7 &7 &1.9060e-12 &12 &12 &13 &13 &4.0894e-07 \\
  CHACONN1   &5   &9  &9  &9  &7.4518e-09 &12 &12 &13 &13 &4.2505e-07 \\
  CHACONN2   &3   &8  &8  &8  & 1.4949e-07 &12 &12 &13 &13 &4.0909e-07 \\
  CONGIGMZ   &4   &13  &13  &13  &1.9994e-07 &29 &43 &44 &30 &9.8767e-07 \\
  DEMYMALO   &2   &12  &12 &12 &1.1713e-08 &13 &13 &14 &14 &2.0000e-08\\
  DIPIGRI   &6  &31  &31 &31 &9.3750e-07 &15 &34 &35 &16 &6.6605e-07 \\
  EXPFITA   &6   &10  &10 &10 & 2.0177e-11 &45 &45 &46 &46 &1.2801e-08 \\
  GIGOMEZ1    &3   &7  &7 &7 &7.6731e-09 &14 &17 &18 &15 &2.0000e-08 \\
  GIGOMEZ2    &5   &6  &6 &6 &8.1379e-13 &12 &12 &13 &13 &4.2531e-07 \\
  GIGOMEZ3   &6   &7  &7 &7 &3.2570e-12 &13 &13 &14 &14 &4.0921e-07\\
  GOFFIN   &2   &2  &2 &2  & 1.8000e-08 &16 &16 &17 &17 &2.0000e-08 \\
  HAIFAS   &4   &13  &13 &13 &8.5087e-07 &33 &49 &50 &34 &1.8655e-07 \\
  HALDMADS  &4  & 11 &11  &11  &1.7572e-06 &25 &30 &31 &26 &4.2154e-07 \\
  HS01    &18 &18 &18 &18 &1.0519e-07   &37 &44 &45 &38 &8.9898e-08\\
  HS02    &1 &8 &8 &8 &1.4460e-07   &14 &19 &20 &15 &6.5832e-07 \\ 
  HS03    &1 &12 &12 &12 &1.0000e-06  &14 &15 &16 &15 &4.0000e-07 \\
  HS04    &2 &3 &3 &3 &7.8400e-08   &6 &6 &7 &7 &3.3231e-07 \\
  HS05    &4  &7 &7 &7 &6.4317e-07 &10  &12 &13 &11 &2.0002e-08\\
  HS06    &4 &9 &9 &9 &2.6760e-07  &8 &15 &16 &9 &1.4904e-07 \\
  HS07    &4 &6 &6 &6 &6.2059e-07   &10 &18 &19 &11 &9.8377e-08\\
  HS08    &5 &5 &5 &5 &5.3291e-08  &6 &8 &9 &7 &1.2020e-07 \\ 
  HS09    &2 &12 &12 &12 &3.9148e-07  &6 &6 &7 &7 &8.7640e-10\\
  HS10    &3  &9 &9 &9 &7.0295e-09  &15  &15 &16 &16 &2.0002e-08\\ 
  HS11    &1  &6  &6  &6  &9.7485e-07  &9  &9  &10  &10  &8.7209e-08 \\ 
  HS12    &4 &23 &23 &23 &7.4528e-07   &8 &11 &12 &9 &2.5019e-07 \\ 
  HS13    &4 &6 &6 &6 &3.6914e-07   &- &- &- &- &- \\
  HS14    &1 &6 &6 &6 &1.9999e-09  &7 &8 &9 &8 &6.2565e-07\\
  HS15    &3 &7 &7 &7 &1.0001e-06   &10 &11 &12 &11 &1.2662e-07\\
  HS16    &7 &8 &8 &8 &7.2900e-07  &17 &20 &21 &18 &2.7163e-07 \\
  HS17    &12 &12 &12 &12 &1.7115e-08  &10 &20 &21 &11 &4.6762e-07  \\
  HS18    &7 &23 &23 &23 &1.0008e-07 &12 &12 &13 &13 &6.3246e-07 \\
  HS19    &3 &15 &15 &15 &5.4498e-07 &17 &18 &19 &18 &3.3091e-08\\
  HS20    &11 &11 &11 &11 &9.7656e-07 &7 &7 &8 &8 &1.6233e-08  \\
  HS21    &9 &9 &9 &9 &8.6337e-07  &11 &14 &15 &12 &1.9919e-08 \\
  HS22    &4 &4 &4 &4 &1.0666e-07   &9 &10 &11 &10 &1.0006e-08 \\
  HS23    &5 &7 &7 &7 &1.0000e-06  &12 &12 &13 &13 &2.0000e-07 \\
  HS24    &3 &4 & 4 & 4 &2.1368e-07  &15 &16 & 17 &16 &1.1547e-08\\
  HS25    &5 &31 &31 &31 &2.6831e-07  &53 &61 &62 &54 &2.3034e-09 \\
  HS26    &19 &26 &26 &26 &8.8071e-07   &20 &73 &74 &21 &5.4745e-07\\
  HS27    &8 &10 &10 &10 &3.3431e-07  &26 &68 &69 &27 &3.4633e-07 \\ 
  HS28    &10 &10 &10 &10 &1.1193e-09 &9 &10 &11 &10 &8.1661e-09  \\ 
  HS29    &7 &7 &7 &7 &8.1570e-07  &12 &15 &16 &13 &1.6638e-07 \\
  HS30    &7 &7 &7 &7 &3.9684e-07  &6 &6 &7 &7 &9.6478e-08 \\   
  HS31    &5 &6 &6 &6 &4.5878e-08  &7 &11 &12 &8 &9.0327e-07 \\   
  HS32    &3 &7 &7 &7 &1.0000e-08  &12 &13 &14 &13 &4.3975e-07  \\   
  HS33    &4 &10 &10 &10 &1.9048e-09 &13 &14 &15 &14 &3.6364e-08 \\ 
  HS34    &6 &7 &7 &7 &1.0000e-09  &15 &22 &23 &16 &8.2253e-07 \\    
  HS35    &6 &6 &6 &6 &7.9198e-09  &11 &11 &12 &12 &4.0000e-07\\
  HS36    &8 &8 &8 &8 &1.2800e-07   &7 &7 &8 &8 &4.4524e-08\\
  HS37    &3 &44 &44 &44 &5.0463e-08  &6 &6 &7 &7 &5.0463e-08\\
  HS38    &8 &10 &10 &10 &2.1930e-07 &33 &39 &40 &34 &6.6676e-08 \\
  HS39    &6 &8 &8 &8 &1.2354e-07 &12 &12 &13 &13 &5.5976e-07 \\
  HS40    &2 &5 &5 &5 &3.9253e-08 &6 &7 &7 &7 &4.2513e-07\\
  HS41    &3 &6 &6 &6 &6.6580e-07 &15 &15 &16 &16 &4.0000e-07\\
  HS42    &4 &4 &4 &4 &4.4721e-07 &8 &10 &11 &9 &5.1943e-08\\
  HS43    &11 &11 &11 &11 &1.6706e-07 &12 &14 &15 &13 &4.7739e-07 \\
  HS44    &9 &12 &12 &12 &1.0000e-09  &14 &16 &17 &15 &8.0000e-08\\
  HS45    &2 &3 &3 &3 &1.0000e-07  &20 &26 &27 &21 &2.0000e-08 \\
  HS47    &6 &22 &22 &22 &7.3975e-07  &23 &29 &30 &24 &9.1222e-07\\
  HS48    &4 &9 &9 &9 &5.5584e-07  &9 &11 &12 &10 &2.3707e-08\\
  HS49    &11 &19 &19 &19 &4.8108e-07  &24 &27 &28 &25 &6.3445e-07 \\
  HS50    &6 &22 &22 &22 &2.5536e-07  &14 &19 &20 &15 &7.6802e-10\\
  HS51    &4 &6 &6 &6 &4.6012e-07  &6 &8 &9 &7 &2.0694e-10\\
  HS52    &2 &4 &4 &4 &5.6162e-07  &8 &12 &13 &9 &9.5541e-07  \\
  HS53    &4 &6 &6 &6 &2.7122e-07  &8 &9 &10 &9 &2.1453e-07 \\
  HS54    &2 &6 &6 &6 &3.0000e-07  &32 &46 &47 &33 &5.2512e-07\\
  HS55    &2 &5 &5 &5 &1.0000e-07  &11 &12 &13 &12 &5.0000e-07 \\
  HS56    &3 &9 &9 &9 &6.3130e-08  &10 &14 &15 &11 &9.4100e-07 \\
  HS57    &3 &7 &7 &7 &9.9998e-07  &19 &19 &20 &20 &1.0000e-07\\
  HS59    &29 &34 &34 &34 &8.0799e-07 &18&36 &37 &19 &4.0000e-07\\
  HS60    &2 &6 &6 &6 &9.0755e-07 &10 &14 &15 &11 &3.5309e-07\\
  HS61    &1 &8 &8 &8 &6.4988e-07 &53 &378 &379 &54 &1.5014e-09\\
  HS62    &3 &7 &7 &7 &5.1189e-07 &11 &32 &33 &12 &2.3206e-07\\
  HS63    &3 &8 &8 &8 &9.6706e-08  &6 &7 &8 &9 &1.8350e-07 \\
  HS64    &3 &109 &109 &109 &4.8495e-07  &52 &129 &130 &53 &4.1454e-07 \\
  HS65    &2 &29 &29 &29 &3.6238e-07  &11 &12 &13 &12 &2.0007e-08  \\
  HS66    &4 &10 &10 &10 &7.4910e-07  &13 &13 &14 &14 &4.0000e-07 \\
  HS68    &61 &102 &102 &102 &9.7253e-07 &47 &144 &145 &48 &5.8547e-09 \\
  HS69    &5 &24 &24 &24 &1.6607e-07 &20 &30 &31 &21 &8.9941e-09\\
  HS70    &29 &30 &30 &30 &2.9045e-07  &36 &38 &39 &37 &8.3840e-07 \\
  HS71    &4 &6 &6 &6 &3.4100e-07  &8 &9 &10 &9 &1.3725e-07\\
  HS72    &- &- &- &- &-  &31 &37 &38 &32 &2.4222e-07 \\
  HS73    &4 &5 &5 &5 &8.0000e-07 &10 &10 &11 &11 &2.5321e-07 \\
  HS74    &7 &387 &387 &387 &2.0008e-07   &12 &15 &16 &13 &4.5589e-07 \\
  HS75    &7 &138 &138 &138 &9.8910e-07  &9 &9 &10 &10 &4.1605e-07 \\
  HS76    &3 &9 &9 &9 &4.4200e-07  &10 &10 &11 &11 &3.1429e-07 \\
  HS77    &1 &9 &9 &9 &7.5937e-08  &14 &16 &17 &15 &1,0311e-07\\
  HS78    &1 &5 &5 &5 &5.3633e-09  &8 &9 &10 &9 &1.0615e-08 \\
  HS79    &1 &5 &5 &5 &5.3633e-09  &12 &12 &13 &13 &8.0514e-07\\
  HS80    &2 &26 &26 &26 &7.3510e-07  &8 &9 &10 &9 &2.5821e-08\\
  HS81    &9 &20 &20 &20 &7.6753e-07 &20 &22 &23 &21 &1.6008e-08 \\
  HS83    &2 &23 &23 &23 &1.0020e-07 &10 &10 &11 &11 &6.8971e-07 \\
  HS84    &5 &14 &14 &14 &4.2019e-07  &14 &14 &15 &15 &1.4291e-07 \\
  HS85    &- &- &- &- &-   &- &- &- &- &- \\
  HS86    &13 &13 &13 &13 &8.5781e-07  &12 &14 &15 &13 &4.7737e-07 \\
  HS87    &- &- &- &- &-  &- &- &- &- &-   \\
  HS88     &9 &13 &13 &13 &5.0669e-07  &28 &41 &42 &29 &1.7695e-08\\
  HS89     &1 &14 &14 &14 &9.9911e-07 &35 &57 &58 &36 &5.5430-09 \\
  HS90     &3 &13 &13 &13 &1.3082e-07   &56 &98 &99 &57 &2.3466e-07 \\
  HS91     &3 &14 &14 &14 &6.0967e-08  &35 &57 &58 &36 &4.1572e-07 \\
  HS92     &7 &13 &13 &13 &3.6465e-08  &37 &56 &57 &38 &4.1461e-07\\
  HS93     &5 &19 &19 &19 &6.2634e-07  &22 &24 &25 &23 &3.6242e-07\\
  HS95     &2 &13 &13 &13 &6.4341e-10 &12 &13 &14 &13 &2.9197e-08  \\
  HS96     &10 &32 &32 &32 &8.7139e-07  &9 &10 &11 &10 &2.2919e-08\\
  HS97     &3 &22 &22 &22 &1.0022e-08 &21 &24 &25 &22 &1.2428e-08  \\
  HS98     &3 &22 &22 &22 &1.0022e-08 &21 &24 &25 &22 &3.2801e-08 \\
  HS99     &- &- &- &- &-  &19 &120 &121 &20 &9.8359e-08\\
  HS100     &11 &27 &27 &27 &5.0151e-08 &15 &34 &35 &16 &6.6605e-07\\
  HS101     &102 &102 &102 &102 &8.6526e-07 &479 &2137 &2138 &480 &4.8109e-08\\
  HS102     &30 &31 &31 &31 &7.0272e-07  &196 &839 &840 &197 &2.1123e-08\\
  HS103     &238 &240 &240 &240 &9.8463e-07 &38 &86 &87 &39 &8.0822e-08 \\
  HS104     &12 &12 &12 &12 &5.0712e-07   &22 &27 &28 &23 &1.8917e-07\\
  HS105    &16 &19 &19 &19 &3.8378e-12  &73 &106 &107 &74 &2.5043e-06\\
  HS106     &- &- &- &- &-   &49 &83 &84 &50 &1.0333e-07 \\
  HS107     &8 &47 &47 &47 &1.7957e-07 &12 &14 &15 &13 &2.4720e-07\\
  HS108     &2 &31 &31 &31  &9.2002e-07  &- &- &- &-  &-\\ 
  HS109    &- &- &- &- &-   &41 &95 &96 &42 &6.1985e-07\\
  HS110    &2 &6 &6 &6 &1.1408e-07  &6 &7 &8 &7 &1.0003e-07 \\
  HS111    &- &- &- &- &-  &48 &77 &78 &49 &6.5283e-07\\
  HS112    &10 &11 &11 &11 &9.1686e-08  &25&35 &36 &26 &1.8308e-07\\
  HS113   &4  &70  &70 &70 &9.1734e-07 &15  &17  &18 &16 &5.1416e-08\\
  HS114   &-  &-  &- &- &-  &34  &41  &42 &35  &2.0946e-09 \\
  HS116   &-  &-  &- &- &-  &93  &110  &111 &94 &7.9268e-07 \\
  HS117   &7 &24 &24 &24 &3.4210e-07 &20 &20 &21 &21 &8.4826e-09 \\
  HS118   &11 &230 &230 &230 &3.0121e-10  &32 &34 &35 &33 &1.7552e-07\\
  HS119   &4 &45 &45 &45 &5.4753e-07 &29 &29 &30 &30 &6.4069e-08 \\
  KIWCRESC   &1   &7  &7 &7 & 9.4502e-07 &12 &12 &13 &13 &4.0134e-07 \\
  MADSEN  &7   &13  &13 &13 &8.6122e-07 &14 &18 &19 &15 &4.6686e-07 \\
  MAKELA1 &2   &9  &9 &9  &3.8496e-07 &11 &13 &14 &12 &4.0000e-07\\
  MAKELA2 &2   &10  &10 &10 &7.3320e-07 &13 &13 &14 &14 &6.4069e-08 \\
  MAKELA3 &1   &19  &19 &19 & 3.5292e-08 &28 &38 &39 &29 &4.0000e-07 \\
  MAKELA4 &1   &1  &1 &1  &2.0000e-08 &38 &38 &39 &39 &3.2000e-07 \\ 
  MIFFLIN1 &1   &5  &5 &5 &1.0000e-06 &10 &10 &11 &11 &3.9997e-07 \\  
  MIFFLIN2 &1   &7   &7 &7 &9.9739e-07 &13 &17 &18 &14 &4.0473e-07 \\  
  PENTAGON &2   &12  &12 &12 &9.9686e-07  &- &- &- &- &- \\  
  POLAK1   &1   &40  &40 &40 &5.7320e-07  &17 &17 &18 &18 &3.9999e-07 \\  
  POLAK3   &4 &18 &18 &18 & 6.4032e-07  &62 &64 &65 &63 &3.2025e-07 \\  
  POLAK5   &2   &6  &6  &6 &7.1586e-09 &- &- &- &- &- \\  
  ROSENMMX &3   &38  &38 &38 & 4.7441e-07 &23 &29 &30 &24 &8.0000e-08 \\  
  S268     &1   &31  &31 &31 &5.0335e-08  &24 &32 &33 &25 &6.1900e-07\\  
  SPIRAL   &8   &115  &115 &115 &5.8464e-08  &97 &161 &162 &98 &4.0000e-07 \\   
  TFI1     &21   &51  &51 &51 &3.9654e-11 &40 &58 &59 &41 &4.3161e-07 \\  
  TFI3     &6   &14  &14 &14 & 7.8059e-07 &22 &22 &23 &23 &4.7093e-08\\  
  WOMFLEF &12   &12  &12 &12 &8.0895e-07 &34 &73 &74 &35 &4.0039e-07 \\ 
  Total     &1138   &3232 &3232 &3232 &- &3449 &7268 &7405 &3620 &- \\ 
  Average     &8   &24 &24 &24 &- &25 &52 &53 &26 &- \\ 
    \hline
\end{longtable}
}
\end{center}

%

\section{Conclusion}\label{sec5}
This paper considers nonlinear optimization problems with general inequality constraints and introduces a second-order descent algorithm based on interior-point methods (SODIPA). The algorithm transforms the linearly constrained subproblem into an unconstrained formulation via the composite-step approach and the reduced-Hessian technique, and computes the tangential step by solving an eigenvalue minimization subproblem through homogenization, thereby retaining second-order information while avoiding the repeated solution of traditional Newton systems; combined with a line search and a barrier fraction rule, it ensures global convergence. Theoretically, under mild assumptions, we prove that SODIPA can find an $\epsilon$-approximate second-order stationary point of the original problem, and establish a global iteration complexity of $O(\epsilon^{-3/2})$ when the barrier parameter is sufficiently small. Preliminary numerical experiments and some comparison results with fmincon are presented to demonstrate the performance of SODIPA.

In future work, we shall incorporate regularization strategies for degenerate cases and combine more robust subproblem solvers and non-monotone line searches to further improve the robustness of the algorithm on difficult instances.

\begin{acknowledgement}
The authors gratefully acknowledge the support of the Natural Science Foundation of Henan Province (252300421993), the National Natural Science Foundation of China (12071133), and the Key Scientifc Research Project for Colleges and Universities in Henan Province (25B110005).
\end{acknowledgement}

\begin{dataa}
There is no data generated or analysed in this paper.
\end{dataa}

\section*{Declarations}
\small  The authors declare that they have no conflict of interest.

\bibliography{inequality}

\end{document}